\documentclass[12pt]{amsart}
\usepackage{mathtools, amssymb, amsmath}
\usepackage[colorlinks=true, linkcolor=blue, citecolor=blue]{hyperref}
\usepackage[hmargin=1 in, vmargin = 1 in]{geometry}
\usepackage{graphicx} % Required for inserting images
\usepackage{ytableau}

\usepackage[capitalise,noabbrev]{cleveref}
\usepackage{colonequals}
\usepackage{enumitem}
\usepackage{mathrsfs}

\makeatletter
\newcommand{\nameditem}[2]{
  \item[(#1)]
  \phantomsection
  \def\@currentlabel{#1}
  \label{#2}}
\makeatother

\definecolor{darkblue}{rgb}{0.0,0,0.7}

\newcommand{\C}{\mathcal{C}}
\newcommand{\D}{\mathcal{D}}

\newcommand{\bb}{\mathsf{b}}

\newcommand{\ch}{\operatorname{ch}}
\newcommand{\chirr}{\operatorname{irr-ch}}
\newcommand{\smch}{\operatorname{sm-ch}}

\newcommand{\R}{R}
\newcommand{\rk}{\operatorname{rk}}
\newcommand{\Hilb}{\operatorname{Hilb}}
\newcommand{\scrL}{\mathscr{L}}

\newtheorem{thm}{Theorem}[section]
\newtheorem{theorem}[thm]{Theorem}
\makeatletter
\if@cref@capitalise
\crefname{thm}{Theorem}{Theorems}
\else 
\crefname{thm}{theorem}{theorems}
\fi
\makeatother
\newtheorem{lem}[thm]{Lemma}
\makeatletter
\if@cref@capitalise
\crefname{lem}{Lemma}{Lemmas}
\else 
\crefname{lem}{lemma}{lemmas}
\fi
\makeatother
\newtheorem{lemma}[thm]{Lemma}
\newtheorem{corollary}[thm]{Corollary}

\theoremstyle{remark}

\newtheorem{remark}[thm]{Remark}
\newtheorem{examplex}[thm]{Example}
\newenvironment{example}
  {\pushQED{\qed}\examplex}
  {\popQED\endexamplex}

\numberwithin{equation}{section}

\AtBeginDocument{%
   \def\MR#1{}
}

\newlength\cellsize 

\savebox6{%
\begin{picture}(15,15)
\put(0,0){\line(1,0){15}}
\put(0,0){\line(0,1){15}}
\put(15,0){\line(0,1){15}}
\put(0,15){\line(1,0){15}}
\end{picture}}

\newcommand\cellify[1]{\def\thearg{#1}\def\nothing{}%
\ifx\thearg\nothing\vrule width0pt height\cellsize depth0pt%
  \else\hbox to 0pt{\usebox6\hss}\fi%
  \vbox to 15\unitlength{\vss\hbox to 15\unitlength{\hss$#1$\hss}\vss}}

\newcommand\tableau[1]{\vtop{\let\\=\cr
\setlength\baselineskip{-10000pt}
\setlength\lineskiplimit{10000pt}
\setlength\lineskip{0pt}
\halign{&\cellify{##}\cr#1\crcr}}}

\newcommand\graysqr[1]{%
  \begin{tikzpicture}
  \filldraw[fill=black!20] (-.26,-.26) rectangle (.26,.26);
  \node at (0,0) {#1};
  \end{tikzpicture}
}

\usepackage[colorinlistoftodos]{todonotes}

\newcommand{\zz}{\mathbb{Z}}
\newcommand{\pp}{\mathbb{P}}
\renewcommand{\O}{\mathcal{O}}
\newcommand{\W}{\mathcal{W}}
\newcommand{\M}{\mathcal{M}}
\newcommand{\T}{\mathcal{T}}
\renewcommand{\H}{\mathcal{H}}
\renewcommand{\L}{\mathcal{L}}
\renewcommand{\P}{\mathcal{P}}
\newcommand{\Sym}{\operatorname{Sym}}
\newcommand{\Pic}{\operatorname{Pic}}
\newcommand{\Perm}{\operatorname{Perm}}
\newcommand{\BN}{\operatorname{BN}}
\usepackage{tikz, tikz-cd}
\usetikzlibrary{decorations.pathreplacing,calc}
\usetikzlibrary{arrows.meta,positioning}
\renewcommand{\c}{\mathsf{Comb}}
\newcommand{\m}{\mathsf{Mon}}

\newcommand{\fc}{\mathfrak{c}}
\newcommand{\fp}{\mathfrak{p}}
\newcommand{\fq}{\mathfrak{q}}
\newcommand{\sC}{\mathsf{C}}
\newcommand{\sB}{\mathsf{B}}
\newcommand{\Hsmch}{\overline{\H}^{\smch}}

\newcommand{\defi}[1]{\textsf{#1}}
\renewcommand{\tilde}{\widetilde}

\usepackage{graphicx} 
\usepackage{wrapfig} 

\title{Construction of monodromy elements in Hurwitz--Brill--Noether theory}
\author{Hannah Larson}
\address[HL]{\parbox{\linewidth}{Dept.\ of Mathematics, University of California, Berkeley, CA, USA}}
\email{\parbox[t]{\linewidth}{hlarson@berkeley.edu}}
\author{Isabel Vogt}
\address[IV]{\parbox{\linewidth}{Dept.\ of Mathematics, Brown University, Providence, RI, USA}}
\email{\parbox[t]{\linewidth}{isabel\_vogt@brown.edu}}

\begin{document}

\maketitle
\begin{abstract}
Hurwitz--Brill--Noether loci parameterize special line bundles on curves which are degree $k$ covers of $\pp^1$. When the universal Hurwitz--Brill--Noether loci
are generically finite covers of the moduli space of degree $k$ covers of $\pp^1$, we prove that their monodromy groups contain a subgroup of permutations generated by certain combinatorially natural operations on $k$-core tableaux.
\end{abstract}

\section{Introduction}

Let \(k\geq 3\) be an integer and consider \(\lambda\) a \defi{\(k-1\)-bounded partition}.  In this paper we work over an algebraically closed field of characteristic \(0\).
We write \(\H_{k, g, 1}\) for the Hurwitz space of degree \(k\) genus \(g\) covers \(f \colon C \to \pp^1\) with one marked point \(q\) of total ramification, which is irreducible by \cite[Theorem 2.9]{mochizuki}.
For \(g \geq |\lambda|\), the Hurwitz--Brill--Noether theorem \cite[Theorem 1.2(5$'$)]{larson.larson.vogt} \cite[Theorem 1.1(5)]{aggarwal} 
proves that there is a unique irreducible component \(\W^\lambda_{\BN}\) of the space of \defi{\(\lambda\)-positive line bundles} \(\W^\lambda \to \H_{k, g, 1}\) dominating \(\H_{k, g, 1}\) (see Section~\ref{sec:Wlam} for definitions). 
As a special case, this includes the (pullbacks to \(\H_{k, g, 1}\) of the) Hurwitz--Brill--Noether splitting loci \(\W^{\vec{e}}_{\BN} \to \H_{k, g}\) studied in \cite{larson.larson.vogt, embedding}.
When \(g = |\lambda|\), \(\W^\lambda_{\BN} \to \H_{k, g, 1}\) is generically finite, and in this paper we construct certain combinatorially defined elements of its monodromy group.  

There is a deep combinatorial structure in the set of \(k-1\)-bounded partitions, which we briefly recall.  The set of \(k-1\)-bounded partitions \(\lambda\) is naturally in bijection with the set of \defi{\(k\)-cores}, which are Young diagrams having no hooks of size \(k\), see \cite[Section 1.2 and Proposition 1.3]{llmssz}. The $k$-core associated to $\lambda$ is denoted $\fc(\lambda)$.
These diagrams are well-studied because of their connection to affine Schubert calculus \cite{lapointe-morse, lam08} and the \defi{affine symmetric group} \(\tilde{S}_k\), the infinite Coxeter group generated by transpositions \(s_0, \dots, s_{k-1}\)  with relations \(s_j^2=1\) and
\begin{equation}\label{eq:Sktilde_rels}
    s_js_\ell = s_\ell s_j \text{ if }j-\ell \not\equiv \pm 1 \pmod{k}, \qquad s_js_{j+1}s_j = s_{j+1}s_j s_{j+1},
\end{equation}
where the generator subscripts are understood modulo \(k\).
A \defi{reduced word} for an affine permutation is a product \(s_{\ell_g} s_{\ell_{g-1}} \cdots s_{\ell_2} s_{\ell_1}\) such that no other expression for this affine permutation is a product of fewer than $g$ transpositions.

The set of \(k\)-cores naturally admits a left action of \(\tilde{S}_k\), and is in \(\tilde{S}_k\)-equivariant bijection with \(\tilde{S}_k/S_k\); this can be identified with the subset of \defi{\(0\)-Grassmannian} permutations in \(\tilde{S}_k\), whose reduced words all begin (from the right) with \(s_0\).  Using this action, a reduced word for a \(0\)-Grassmannian permutation in \(\tilde{S}_k\) corresponds to a \defi{\(k\)-core tableau}: a filling \(T\) of \(\fc(\lambda)\) using symbols \(\{1, \dots, g\}\) that is increasing along rows and down columns, and such that the value of the column minus row of any box containing \(i\) is well-defined modulo \(k\).  We write \(T[i] \in \zz/k\zz\) for the reduced residue modulo \(k\) of this value.  Under this correspondence between reduced words \(w\) and \(k\)-core tableaux \(T\), the \(i\)th generator in \(w\) (reading from the right) is \(s_\ell\) precisely when \(T[i] = \ell\).

\begin{example}\label{ex:321}
Let \(k=4\) and consider the \(3\)-bounded partition \(\lambda = (3, 2, 1)\) with \(g = |\lambda| = 6\).  The corresponding \(4\)-core is \(\fc(\lambda) = (5, 2, 1)\).  There are four possible \(4\)-core tableaux on \(\fc(\lambda)\), shown below, together with the corresponding reduced words.
    \[
\tableau{
1&3&4&5& 6\\
2&6\\
4\\
} \qquad
\tableau{
1&2&3&4& 6\\
4&6\\
5\\
} \qquad
\tableau{
1&2&3&4&5\\
4&5\\
6\\
} \qquad 
\tableau{
1&2&4&5& 6\\
3&6\\
4\\
}
\]
\[s_0s_3s_2s_1s_3s_0  \quad \qquad \ s_0s_2s_3s_2s_1s_0 \quad \qquad \ s_2s_0s_3s_2s_1s_0 \quad \qquad \ s_0s_3s_2s_3s_1s_0 \  \qedhere\]
\end{example}

Write \(\T^k(\lambda)\) for the set of \(k\)-core tableaux on \(\fc(\lambda)\) and \(N(\lambda)\) for the cardinality of this set.  Given the bijection between \(\T^k(\lambda)\) and the set of reduced words for the corresponding \(0\)-Grassmannian affine permutation, we will allow ourselves to describe \(T \in \T^k(\lambda)\) in terms of its corresponding reduced word.
The two relations~\eqref{eq:Sktilde_rels} give rise to permutations of \(\T^k(\lambda)\):

    \begin{enumerate}
        \item The \defi{\(i\)th commutation \(\sC_{i,n}\) at distance \(\pm n\)}, \(2 \leq n \leq \lfloor k/2 \rfloor\) and \(1 \leq i \leq g-1\), sends a reduced word \(w = ... s_{\ell_{i+1}}s_{\ell_i} ...\) to \(\sC_{i,n}(w) = ... s_{\ell_{i}}s_{\ell_{i+1}} ...\) if \(\ell_i - \ell_{i+1} \equiv \pm n \pmod{k}\), and to \(w\) otherwise. 
     
        \item The \defi{\(i\)th braid \(\sB_i\)}, \(1 \leq i \leq g-2\), sends a reduced word \(w = ... s_{\ell_{i+2}}s_{\ell_{i+1}}s_{\ell_i} ...\) to \(\sB_{i}(w) = ... s_{\ell_{i+1}}s_{\ell_{i}} s_{\ell_{i+1}} ...\) if \(\ell_i = \ell_{i+2}\) and \(\ell_{i+1} - \ell_{i} \equiv \pm 1 \pmod{k}\), and to \(w\) otherwise.  
    \end{enumerate}

We write \(\sC_i \colonequals \prod_{n=2}^{\lfloor k/2 \rfloor} \sC_{i,n}\).
In Example~\ref{ex:321}, the commutation \(\sC_2 = \sC_{2,2}\) exchanges the first tableau and last tableau and fixes the other two.  The braid \(\sB_3\) exchanges the second tableau and the last tableau and fixes the other two.  We write \(\c(\lambda) \subset \Perm(\T^k(\lambda))\) for the subgroup generated by the \(\sC_{i,n}\) and \(\sB_i\).

\medskip

This deep combinatorial structure is reflected in the geometry of the cover \(\W^\lambda_{\BN} \to \H_{k, g, 1}\).  First of all, the degree of this cover is \(N(\lambda)\), the number of \(k\)-core tableaux on \(\fc(\lambda)\).  In fact, there is a point \([X, p^g]\) in a partial compactification \(\overline{\H}_{k, g, 1}^{\smch}\) over which the cover \(\W^\lambda_{\BN}\) extends, such that the fiber \(W^\lambda(X, p^g)\) is naturally in bijection with \(\T^k(\lambda)\).  

The goal of this paper is to show that the combinatorics of \(\T^k(\lambda)\) is further reflected in the geometry of \(\W^\lambda_{\BN} \to \H_{k, g, 1}\).  The \defi{monodromy group \(\m(\lambda)\)} of the cover \(\W^\lambda_{\BN} \to \H_{k, g, 1}\) is the Galois group of the Galois closure of the function field of \(\W^\lambda_{\BN}\) over the function field of \(\H_{k, g, 1}\).  Choosing \([X, p^g]\) as a basepoint yields an identification \(\m(\lambda) \subset \Perm(\T^k(\lambda))\).

\begin{theorem}\label{thm:comb_in_mon}
   We have $\c(\lambda) \subset \m(\lambda) \subset \Perm(\T^k(\lambda))$. 
\end{theorem}

In \cite{GLPV}, the authors, together with Gonz\'alez and Pechenik, use this result to show that the monodromy groups \(\m(\lambda)\) are large outside of three infinite families.

\begin{remark}[Characteristic assumption]
The assumption that the characteristic is \(0\) enters only in Sections~\ref{sec:eq_for_dmn} and \ref{sec:roots} to show that \(\mathsf{B}_i \in \m(\lambda)\).  The argument in Section~\ref{sec:g2} shows that \(\mathsf{C}_{i,n} \in \m(\lambda)\) in any characteristic greater than \(k\) (where an argument analogous to \cite{fulton} can be used to deduce the irreducibility of \(\H_{k, g, 1}\) from the corresponding result in characteristic \(0\)).  The argument in Sections~\ref{sec:eq_for_dmn} and \ref{sec:roots} relies on nonvanishing of certain sums of (complex) roots of unity.  If this argument was generalized to positive characteristic \(p > k\), Theorem~\ref{thm:comb_in_mon} would hold in that level of generality.
(If the characteristic is only assumed to not divide \(2k\) --- in which case we do not know that \(\H_{k, g, 1}\) is irreducible ---  
the conclusion of Theorem~\ref{thm:comb_in_mon} would hold for the monodromy group of the restriction of $\W^\lambda$ to the unique component of $\H_{k,g,1}$ containing $[X, p^g]$ in its boundary, using \cite[Proposition 10.7]{larson.larson.vogt} to ensure that the image of $R_2$ or $R_3$ under the map to $\overline{\H}_{k,g,2}^{\ch} \to \overline{\H}_{k,g,1}^{\ch}$ lie in this component.)
\end{remark}

\subsection{Strategy of proof}\label{sec:outline}

Since \(\c(\lambda)\) is generated by the commutations \(\sC_{i,n}\) and braids \(\sB_i\), it suffices to show that \(\sC_{i,n}, \sB_i \in \m(\lambda)\) for each $i$ and $n$.  In Section~\ref{sec:Wlam}, we recall the notion of \defi{\(\lambda\)-positive limit line bundles} on a nodal chain curve.  As proved in \cite{larson.larson.vogt, aggarwal}, this allows us to extend the cover \(\W^\lambda \to \H_{k, g, 1}\) to a partial compactification \(\overline{\H}_{k, g, 1}^{\smch}\), parameterizing chains of smooth curves equipped with a degree \(k\) map to a chain of \(\pp^1\)'s together with a marked point of total ramification on an extremal component. 
We will write $\C^{\smch}_1$ and $\fq_1$ for the universal curve and marked point over $\overline{\H}_{k,g,1}^{\smch}$.

In fact, because of the structure of the argument, it will be more convenient to pull back to the Hurwitz space \(\H_{k, g, 2} \subset \M_{g, 2}\) consisting of pointed curves \((C, p, q)\) where \(\O_C(p-q)\) has exact order \(k\), and its partial compactification \(\Hsmch_{k, g, 2}\), which maps to $\Hsmch_{k,g,1}$ by forgetting the point $p$. In Section \ref{sec:X}, we recall the special degeneration \([X, p^0, p^g]\in \overline{\H}_{k, g, 2}^{\smch}\) that is a chain of \(g\) elliptic curves, such that the nodes on each component differ by exact \(k\)-torsion. We write $\C^{\smch}$ for the universal curve over $\overline{\H}_{k,g,2}^{\smch}$, equipped with universal sections $\fp$ and $\fq$.
The cover \(W^\lambda(\C^{\smch}, \fq) \to \Hsmch_{k, g, 2}\) 
is \'etale in a neighborhood of \([X, p^0, p^g]\), and  \(W^\lambda(X, p^g) = W^\lambda(\C^{\smch}, \fq)|_{[X, p^0,p^g]}\) is naturally in bijection with \(\mathcal{T}^k(\lambda)\). These covers are related by the following diagram, in which all squares are cartesian.

\begin{center}
\begin{tikzcd}[column sep=small, row sep = small]
& \overline{\W} \colonequals W^\lambda(\mathcal{C}^{\smch}, \fq) \arrow{dd} \arrow{rr} && W^\lambda(\mathcal{C}^{\smch}_1, \fq_1) \arrow{dd} & \arrow{l} \W^\lambda \arrow{dd}\\
\mathcal{T}^k(\lambda) = W^\lambda(X, p^g) \arrow{rr} \arrow{ur} \arrow{dd} && W^\lambda(X, p^g) \arrow{ur} \arrow{dd} \\
& \overline{\H}\colonequals \overline{\H}_{k,g,2}^{\smch} \arrow{rr} &&  \overline{\H}_{k,g,1}^{\smch} & \arrow{l} \H_{k,g,1} \\
{[}X, p^0, p^g{]} \arrow{ur} \arrow{rr} && {[}X, p^g{]} \arrow{ur}
\end{tikzcd}
\end{center}

Since $\H_{k,g,1} \to \Hsmch_{k,g,1}$ is open, the monodromy group $\m(\lambda)$ is the same as the monodromy group of $W^\lambda(\C^{\smch}_1, \fq_1) \to \Hsmch_{k,g,1}$. Moreover, considering the fiber diagram above, the monodromy group of $\overline{\W} \to \overline{\H}$ is a subgroup of $\m(\lambda)$. It therefore suffices to prove that $\mathsf{C}_{i,n}$ and $\mathsf{B}_i$ are contained in the monodromy group of $\overline{\W} \to \overline{\H}$.

Write \(\{T_1, \dots, T_N\} \colonequals \mathcal{T}^k(\lambda)\).
As in \cite[Section 3.5]{vakil}, 
we have that $\mathsf{C}_{i,n}$ (respectively, $\mathsf{B}_{i}$) is in the monodromy group of $\overline{\W} \to \overline{\H}$ if and only if
\((T_1, \dots, T_N)\) and \((\sC_{i,n}T_1, \dots, \sC_{i,n}T_N)\) (respectively, \((T_1, \dots, T_N)\) and \((\sB_{i}T_1, \dots, \sB_{i}T_N)\)) are in the same irreducible component of \(\overline{\W} \times_{\overline{\H}} \cdots \times_{\overline{\H}} \overline{\W}\).

Following an idea in \cite[Section 10]{larson.larson.vogt}, we restrict the covers \(W^\lambda(\C^{\smch}, \fq)\) to certain subloci in \(\Hsmch_{k, g, 2}\) where we smooth one or two nodes in the chain of elliptic curves \(X\) to a smooth genus \(2\) or \(3\) curve.  Over these loci isomorphic to \(\H_{k, 2, 2}\) (respectively, \(\H_{k, 3, 2}\)) the cover \(W^\lambda(\C^{\smch}, \fq)\)  breaks up into multiple components dominating \(\H_{k, 2, 2}\) (respectively, \(\H_{k, 3, 2}\)).  In order to show that \((T_1, \dots, T_N)\) and \((\sC_{i,n}T_1, \dots, \sC_{i,n}T_N)\) (respectively, \((T_1, \dots, T_N)\) and \((\sB_{i}T_1, \dots, \sB_{i}T_N)\)) are in the same irreducible component of \(\overline{\W} \times_{\overline{\H}} \cdots \times_{\overline{\H}} \overline{\W}\), it suffices to analyze fiber products of these components over \(\H_{k, 2, 2}\) (respectively, \(\H_{k, 3, 2}\)).  To do this, we extend these covers to another partial compactification \(\H_{k, 2, 2} \subset \overline{\H}_{k, 2, 2}^{\ch}\) (respectively, \(\H_{k, 3, 2} \subset \overline{\H}_{k, 3, 2}^{\ch}\)) and pull back to certain loci \(R_2 \to \overline{\H}_{k, 2, 2}^{\ch}\) (respectively, \(R_3 \to \overline{\H}_{k, 3, 2}^{\ch}\)).  We have that \(R_g\) is open in \(\Sym^g \pp^1\), so over this locus we can compute a birational model for these covers explicitly in coordinates.
This is achieved in Sections~\ref{sec:g2} and~\ref{sec:g3} for \(g=2\) and \(3\) respectively.  
The \(g=2\) case is only a modest extension of \cite[Section 10]{larson.larson.vogt}, but the \(g=3\) case (needed to show that braids are monodromy elements) is substantially more subtle.  Code verifying the computational claims in Section~\ref{sec:g3} is available at our \href{https://github.com/ivogt161/construction_monodromy}{GitHub Repository}.

\subsection*{Acknowledgements}
Thanks to Eric Larson for collaborating on \cite{larson.larson.vogt}, where many of the ideas going into this paper were first developed.  Thank you also to Nicolle Gonz\'alez and Oliver Pechenik for helpful conversations and for collaborating on \cite{GLPV}, which was part of the motivation for this paper.
H.L.\ was partially supported by the Clay Research Fellowship and NSF grant DMS-2544727.
 I.V.\ was partially supported by NSF grant DMS-2338345.

\subsection*{AI Declaration}
Together with \cite{GLPV}, this project was begun in May 2025.  No AI assistance was used at all in producing the initial version of this paper.  Upon completion, we obtained a preliminary referee report from Claude Fable 5.2 and made several minor changes in response.  In addition to typos, Claude flagged that the arguments in Section~\ref{sec:roots} require characteristic \(0\), that in Lemma~\ref{eq:branchYn}, the cover \(Y(k/2) \to \H_{k, 2, 2}\) is \'etale (necessitating considering the model over all of \(\mathbb{A}^2\)), that \(n \not\equiv \pm1\) in Lemma~\ref{lem:bpf}, and that further justification should be given for the fact that the covers considered in Section~\ref{sec:45proof} are finite flat over an open containing \(R_3\) (leading us to write the newly added Lemma~\ref{lem:flatness}).  The initial draft and AI referee reports are available upon request.

\section{\(\lambda\)-positive (limit) line  bundles}\label{sec:Wlam}

In this section we review the definition of \(\lambda\)-positive (limit) line bundles, first on smooth curves (Section~\ref{sec:lampos}) and then on chains of smooth curves (Section~\ref{sec:llb}).  This leads to the family \(W^\lambda(\C^{\smch}) \to \overline{\H}^{\smch}_{k, g, 2}\) extending the pullback of $\W^\lambda \to \H_{k,g,1}$ to \(\H_{k, g, 2}\) to a partial compactification (see Section~\ref{sec:Hkg2}).  
In Section~\ref{sec:X} we recall that in the special case of a chain \([X, p^0, p^g] \in \Hsmch_{k, g, 2}\) of \(g\) elliptic curves with nodes differing by exact \(k\)-torsion, the fiber \(W^\lambda(X, p^g)\) of \(W^\lambda(\C^{\smch})\) is naturally in bijection with \(\T^k(\lambda)\).

\subsection{\(\lambda\)-positive line bundles on a smooth curve}\label{sec:lampos}

Let \(\lambda = (\lambda_1, \dots, \lambda_r)\) be a \(k-1\)-bounded partition; we will conflate partitions and the corresponding left-justified Young diagrams with \(\lambda_i\) boxes in row \(i\) (starting with row \(1\) at the top).  
We can also describe the Young diagram in coordinates, with the upper left corner sitting at the point \((0,0)\).  Using these coordinates, the \defi{content} of a box is the sum of the coordinates of its lower right (equivalently, upper left) corner.
We write \(\ell(\lambda) = r\) for the length of the first column and \(|\lambda| = \lambda_1 + \cdots + \lambda_r\) for the total number of boxes.  Recall that the hook length of a box \(\bb\) in a Young diagram is the number of boxes below and to the right of \(\bb\) (counting the box \(\bb\) exactly once).

Let \((f \colon C \to \pp^1, q)\in \H_{k,g, 1}\) denote a smooth curve \(C\) equipped with a degree \(k\) map to \(\pp^1\) that is totally ramified at the point \(q \in C\).
We briefly review the definition of \(W^\lambda(C, q)\) from \cite[Remark 2.10]{aggarwal}. (Aggarwal works in a more general setting of any permutation \(\tau\) in the extended affine symmetric group and associates to a cover \(f \colon C \to \pp^1\) with \textit{two} points \(p \neq q \in C\) of total ramification a \defi{transmission locus} \(W^\tau(C, p, q)\).  In this paper, we only consider the special case where the affine permutation is \(0\)-Grassmannian, and hence corresponds to a \(k-1\)-bounded partition.)

First, we must recall the definition of the \(k\)-core \(\fc(\lambda)\) associated to \(\lambda\) from \cite[Section 1.2 and Proposition 1.3]{llmssz}.  Starting with the bottom row of \(\lambda\) and working upwards, slide each row of $\lambda$ rightward until no box in that row has hook length $\geq k$. Putting back in the vacated boxes (pictured in grey below) defines a Young diagram $\fc(\lambda)$. For example, when \(k=4\), for the partition \(\lambda\) from Example~\ref{ex:321}, we have:
\[\lambda = (3, 2, 1) = \tableau{
{} & {} & {} \\
{} & {} \\
{}
} 
\qquad  \xlongrightarrow{\fc} \qquad 
\tableau{
\graysqr{} & \graysqr{} & {} & {} & {} \\
{} & {} \\
{}
} = \fc(\lambda)
\]

Let \(L\) be a line bundle on \(C\).  Let \(\Gamma(L, q)\) be the Young diagram whose boundary consists of the lattice points
\[\{(h^0(C, L(aq)), -h^1(C, L(aq))) : a \in \zz\}.\]
By \cite[Remark 2.10]{aggarwal}, this is a \(k\)-core.  
For a given degree \(d\), we define the locus of \defi{\(\lambda\)-positive line bundles} by 
\[W^\lambda(C, q) \colonequals \{L \in \Pic^d C : \fc(\lambda) \subset \Gamma(L, q)\}.\]
Twisting by the marked point \(q \in C\) gives isomorphisms between the loci \(W^\lambda(C, q)\) in different degrees.

The set $W^\lambda(C, q)$ naturally admits a scheme-structure as a finite intersection of determinantal loci corresponding to conditions \(h^0(C, L(aq)) \geq s_\lambda(a)\), for finitely many values of \(a \in \zz\), as we now describe.
The Young diagram \(\fc(\lambda)\) is contained in the Young diagram \(\Gamma(L, q)\) if and only if for each point
\((i, j)\) in the boundary of \(\fc(\lambda)\) (with both \(i\neq 0\) (equivalently \(i >0\)) and \(j \neq 0\) (equivalently \(j < 0\))), we have \((i,j) \in \Gamma(L, q)\), meaning $(i,j)$ lies on the boundary of $\Gamma(L, q)$ or inside this shape.  Define \(a_{(i,j)} \colonequals i+j - (d+1-g)\).  Given $(i,j)$ on the boundary of $\fc(\lambda)$, we claim that \((i,j) \in \Gamma(L, q)\) if and only if \(h^0(C, L(a_{(i, j)}q)) \geq i \equalscolon s_\lambda(a_{(i,j)})\).
Indeed, by the Riemann--Roch theorem and the definition of \(a_{(i,j)}\), we have
\[h^0(C, L(a_{(i,j)}q)) - h^1(C, L(a_{(i,j)}q)) = d+a_{(i,j)}+1 - g = i+j.\]
Hence, the point on the boundary of \(\Gamma(L, q)\) corresponding to the value \(a_{(i,j)} \in \zz\) must lie on the same translate of the antidiagonal as \((i,j)\). No other point in the boundary of \(\Gamma(L, q)\) lies on this translate of the antidiagonal.
Thus \((i,j) \in \Gamma(L, q)\) if and only if the \(x\)-coordinate \(h^0(C, L(a_{(i,j)}q))\) is at least \(i\), as claimed.
Since the boundary of \(\fc(\lambda)\) is finite, this corresponds to finitely many conditions.

\subsection{Limit line bundles}\label{sec:llb}

A \defi{(smooth) chain curve} is a nodal curve whose dual graph is a single linear segment.  In particular, all chain curves are of compact type.
We briefly recall the notion of a limit line bundle from \cite[Section 3]{larson.larson.vogt}.
Let \(\C \xrightarrow{\mathfrak{f}} \P \to B\) be a family of degree \(k\), genus \(g\) covers of genus \(0\) curves over an irreducible, smooth base \(B\), together with a section \(\fq \colon B \to \C\).  We make the following assumptions:
\begin{enumerate}
    \item\label{it:A1} The total space \(\C\) is smooth;
    \item\label{it:A2} The generic fibers \(\C^*\) and \(\P^*\) are smooth curves of genera \(g\) and \(0\), respectively;
    \item\label{it:A3} For every geometric point \(b \in B\), the fibers \(\C_b\) and \(\P_b\) are chain curves with the same number of components; 
    \item\label{it:A4} The section \(\fq \colon B \to \C\) meets every geometric fiber in an extremal component of the chain.  This gives rise to an orientation of the chain curves \(\C_b\) and \(\P_b\) \textit{towards} this point;
    \item\label{it:A5} The degree \(k\) map \(\mathfrak{f}_b \colon \C_b \to \P_b\) sends the \(i\)th component \(\C_b^i\) to the \(i\)th component \(\P^i_b\) and the nodes \(p^{i-1},p^i \in \C^i_b\) are points of total ramification for this map (this is vacuous if \(\C_b\) is smooth and there is only one node if \(\C_b^i\) is an extremal component);
    \item\label{it:A6} The section \(\fq_b\) is a point of total ramification for the map of the last component.
\end{enumerate}

\begin{remark}
    Let \(b\in B\) be a geometric point and write \(\C_b = \C_b^1 \cup_{p^1} \dots \cup_{p^{n-1}} \C_b^n\).  Since \(\fq_b\) is a point of total ramification on \(\C_b^n\), we have \(k \fq_b \sim kp^{n-1}\) on the smooth curve \(\C_b^n\).
\end{remark}

Given a line bundle \(\L^*\) on \(\C^*\), assumption \eqref{it:A1} guarantees that it admits an extension to \(\L\), a line bundle on all of \(\C\).  Hence, for any geometric point \(b \in B\), this gives rise to a limit \(\L_b\) of \(\L^*\) on \(\C_b\).  This limit is \textit{not} unique.  Indeed, as explained in \cite[Section 3]{larson.larson.vogt}, for any geometric point \(b \in B\), the limits of \(\L^*\) on 
\[\C_b = \C_b^1 \cup_{p^1} \dots \cup_{p^{n-1}} \C_b^n \] 
are in bijection with degree distributions \(\vec{d} = (d^1, \dots, d^n)\) such that \(d = \sum_{i=1}^n d^i\); the limit \(\L^{\vec{d}}_b\) corresponding to a given degree distribution \(\vec{d}\) has degree \(d^i\) on the \(i\)th component \(\C_b^i\).  Any one limit determines all others by repeated chip-firing, which corresponds to twisting by the nodes \cite[Equation (3)]{larson.larson.vogt}:
\begin{equation}\label{eq:chip_fire}
\L_b^{(d^1, \dots, d^{i-1} + 1, d^i - 2, d^{i+1} + 1, \dots, d^n)}|_{\C_b^j} = \begin{cases}
    \L_b^{(d^1, \dots, d^{i-1}, d^i, d^{i+1}, \dots, d^n)}|_{\C_b^{i-1}}(p^{i-1}) & : j = i-1 \\
    \L_b^{(d^1, \dots, d^{i-1}, d^i, d^{i+1}, \dots, d^n)}|_{\C_b^{i}}(-p^{i-1} - p^{i}) & : j = i \\
    \L_b^{(d^1, \dots, d^{i-1}, d^i, d^{i+1}, \dots, d^n)}|_{\C_b^{i+1}}(p^{i}) & : j = i+1 \\
    \L_b^{(d^1, \dots, d^{i-1}, d^i, d^{i+1}, \dots, d^n)}|_{\C_b^{j}} & : \text{else.} \\
\end{cases}
\end{equation}
In the edge cases \(i=1\) (respectively, \(i=n\)), there is no such node \(p^{i-1}\) (respectively, \(p^{i}\)), and so the second line of \eqref{eq:chip_fire} should be interpreted as twisting down only by \(p^i = p^1\) (respectively, \(p^{i-1} = p^{n-1}\)), and the change to $d^i$ in the superscript on the left-hand side is only by $1$.

A \defi{limit line bundle} of degree \(d\) on the chain curve \(\C_b\) is an equivalence class of line bundles of total degree \(d\) on \(\C_b\) modulo the equivalence relation generated by~\eqref{eq:chip_fire}.  
Note that when \(\C_b\) is irreducible (and hence smooth), a limit line bundle of degree \(d\) is simply a line bundle of degree \(d\) on \(\C_b\).
We write \(\Pic^d(\C_b)\) for the space of limit line bundles of degree \(d\) on \(\C_b\).  Given any one degree distribution \(\vec{d}\) with \(\sum_i d^i = d\), there is a unique representative for each equivalence class that has degree distribution \(\vec{d}\); in other words, we have an isomorphism
\[\Pic^d(\C_b) \simeq \Pic^{\vec{d}}(\C_b) \colonequals \prod_{i=1}^n \Pic^{d^i}(\C_b^i),\]
and therefore we can represent limit line bundles as actual line bundles with fixed degree distribution.
Given a limit line bundle \(L\), we will write \(L^{\vec{d}}\) for the corresponding line bundle with degree distribution \(\vec{d}\).

An insight of Eisenbud--Harris \cite{eisenbud.harris.lls} is that it is useful to have a more symmetric way to represent limit line bundles.  Given any \(1 \leq i \leq n\) --- which we think of as corresponding to the \(i\)th component \(\C^i_b\) --- let \(\vec{d}^i = (0, \dots, 0, d, 0, \dots, 0)\) be the degree distribution with \(d\) in position \(i\) and \(0\) in all other positions.
The \defi{\(\C^i_b\)th aspect} of a limit line bundle \(L\) is
\[L^{\C^i_b} \colonequals L^{\vec{d}^i}|_{\C^i_b} \in \Pic^d(\C^i_b).\]
We will allow ourselves to write simply \(L^i = L^{\C^i_b}\) and call this the \(i\)th aspect when the oriented chain curve \(\C_b\) is clear.  The map that associates to a limit line bundle its tuple of aspects
\[\Pic^d(\C_b) \xlongrightarrow{\simeq} \prod_{i=1}^n \Pic^d(\C_b^i), \qquad L \mapsto (L^1, \dots, L^n)\]
gives a convenient way to represent limit line bundles, and we often conflate a limit line bundle and its tuple of aspects.

For any geometric point \(b \in B\) and line bundle \(L^{\vec{d}} \in \Pic^{\vec{d}}(\C_b)\), we define the \(k\)-core \(\Gamma(L^{\vec{d}}, \fq_b)\) exactly as in the previous section to be the Young diagram whose boundary consists of the lattice points
\[\{(h^0(\C_b, L^{\vec{d}}(a \fq_b)), -h^1(\C_b, L^{\vec{d}}(a \fq_b))) : a \in \zz\}.\]
A limit line bundle \(L \in \Pic^d(\C_b)\) is called \defi{\(\lambda\)-positive} if for all degree distributions \(\vec{d}\) with \(\sum d^i = d\), we have \(\fc(\lambda) \subset \Gamma(L^{\vec{d}}, \fq_b)\) (\cite[Definition 3.4]{larson.larson.vogt} and \cite[Section 3.2]{aggarwal}).  Write
\[W^\lambda(\C_b, \fq_b) = \left\{L \in \Pic^d(\C_b) : \fc(\lambda) \subset \Gamma(L^{\vec{d}}, \fq_b) \text{  for all \(\vec{d}\) with \(\sum_i d^i = d\)}\right\}\]
for the set of \(\lambda\)-positive limit line bundles.

As for smooth curves, for fixed \(\lambda\), the condition \(\fc(\lambda) \subset \Gamma(L^{\vec{d}}, \fq_b)\) is equivalent to finitely many determinantal conditions 
\begin{equation}\label{eq:h0geq}
h^0(\C_b, L^{\vec{d}}(a \fq_b)) \geq s_\lambda(a), 
\end{equation}
where \(s_\lambda(a)\) depends only on \(\lambda\) (and so is the same for all \(\vec{d}\)).  Varying \(\vec{d}\) with \(\sum_i d^i = d\), it suffices to verify the condition~\eqref{eq:h0geq} for finitely many \(\vec{d}\) (for example, those with \(d^i \geq  -1\) for \(1 \leq i \leq n-1\) and \(d^n \geq -a - 1\)).
Hence the set \(W^\lambda(\C_b, \fq_b)\) naturally has a scheme structure as a finite intersection of determinantal varieties.

These descriptions of \(W^\lambda(\C_b, \fq_b)\) for any geometric point \(b \in B\) fit together into a proper scheme \(W^\lambda(\C, \fq)\) over \(B\), as we now recall from \cite[Section 3]{larson.larson.vogt}. Work locally near a geometric point \(b \in B\).  Fix a degree distribution \(\vec{d}\) on \(\C_b\).  This determines a proper \(\Pic^d(\C/B) \to B\) in a neighborhood of \(b \in B\), where the degree distribution on any chain curve is given by combining adjacent entries of \(\vec{d}\) according to which nodes are smoothed.  Let \(\scrL\) denote a universal bundle.
The basechange of \(\fq \colon B \to \C\) gives a section \(  \Pic^d(\C/B) \to \Pic^d(\C/B) \times_B \C\), which, by slight abuse of notation, we also denote \(\fq\).
Ranging over all degree distributions \(\vec{d}\), the scheme \(W^\lambda(\C, \fq)\) is defined by finitely many Fitting support conditions 
\[\rk R^1\pi_* \scrL(a\fq) \geq s_\lambda(a) - (d+a+1-g),\] 
where \(\pi \colon \Pic^d(\C/B) \times_B \C \to \Pic^d(\C/B)\).
See \cite[Section 3]{larson.larson.vogt} for more details in the case that \(\lambda\) corresponds to a splitting type, which translate mutatis mutandis to this slightly more general setting.

\medskip

\subsection{Degeneration to a chain of elliptic curves}\label{sec:X}

In this section we recall the chain of elliptic curves degeneration \(X\) used in \cite{larson.larson.vogt, aggarwal}. Let \(E^1, \dots, E^g\) be genus \(1\) curves and let \(p^{i-1}, p^i\) be points on \(E^i\) such that \(\O_{E^i}(p^i - p^{i-1})\) has exact order \(k\).  We denote by \(X\) the nodal curve obtained by joining \(p^i\) on \(E^i\) and \(E^{i+1}\) in a node:
\begin{center}
\begin{tikzpicture}
\draw (0, 0) .. controls (1, -1) and (2, -1) .. (3, 0);
\draw (2, 0) .. controls (3, -1) and (4, -1) .. (5, 0);
\draw (4, 0) .. controls (5, -1) and (6, -1) .. (7, 0);
\filldraw (7.8, -0.5) circle[radius=0.02];
\filldraw (7.5, -0.5) circle[radius=0.02];
\filldraw (7.2, -0.5) circle[radius=0.02];
\draw (8, 0) .. controls (9, -1) and (10, -1) .. (11, 0);
\draw (10, 0) .. controls (11, -1) and (12, -1) .. (13, 0);
\filldraw (0.5, -0.42) circle[radius=0.03];
\filldraw (2.5, -0.42) circle[radius=0.03];
\filldraw (4.5, -0.42) circle[radius=0.03];
\filldraw (10.5, -0.42) circle[radius=0.03];
\filldraw (12.5, -0.42) circle[radius=0.03];
\draw (0.5, -0.75) node{$p^0$};
\draw (2.5, -0.75) node{$p^1$};
\draw (4.5, -0.75) node{$p^2$};
\draw (10.5, -0.8) node{$p^{g - 1}$};
\draw (12.5, -0.8) node{$p^g$};
\draw (1.5, -0.95) node{$E^1$};
\draw (3.5, -0.95) node{$E^2$};
\draw (5.5, -0.95) node{$E^3$};
\draw (9.5, -0.95) node{$E^{g - 1}$};
\draw (11.5, -0.95) node{$E^g$};
\end{tikzpicture}
\end{center}
The curve \(X\) is a chain curve with \(g\) components.  It is equipped with a map of degree \(k\) to a chain of \(g\) rational curves given by the pencil in the linear system \(|\O_{E^i}(kp^{i-1})| = |\O_{E^i}(kp^i)|\) spanned by $kp^{i-1}$ and $kp^i$ on \(E^i\).  By the theory of admissible covers, this curve and map smooth to a degree \(k\) map from a smooth curve to \(\pp^1\), and the points \(p^0\) and \(p^g\) smooth to points of total ramification.  To match the convention in \cite[Equation (21)]{aggarwal}, we will use the point \(p^g\) to define the one point \(\fq\) of total ramification for a smoothing of \(X\).

It is proved in \cite{larson.larson.vogt,aggarwal} that \(W^\lambda(X, p^g)\) is a flat limit of \(W^\lambda(\C^*, \fq^*)\) for a smoothing \(\C^*\) of \(X\).  When \(g = |\lambda|\), the locus \(W^\lambda(X, p^g)\) is a set of reduced points naturally in bijection with \(\mathcal{T}^k(\lambda)\) \cite[Section 4, Theorem 7.5 and Corollary 7.6]{larson.larson.vogt}, \cite[Section 3.2 and Proposition 4.6]{aggarwal}, as we now recall.  Given a $k$-core tableau \(T \in \mathcal{T}^k(\lambda)\), we define a limit line bundle \(L_T = (L^1_T, \dots, L^g_T)\) of degree \(d\) by
\begin{equation} \label{eq:LTdef} L_T^i \colonequals \O_{E^i}((T[i]+i-1)p^{i-1} + (d-T[i]-i+1)p^i).
\end{equation}
With this notation, one has
\[W^\lambda(X, p^g) = \{L_T : T \in \mathcal{T}^k(\lambda)\}.\]

\subsection{The universal space of \(\lambda\)-positive limit line bundles over the Hurwitz space with two points of total ramification}\label{sec:Hkg2}

Although we only need one point of total ramification to define \(W^\lambda\), having two marked points of total ramification plays better with induction (since all of the interior components of a chain curve \(\C_b\) for a family \(\C \to B\) satisfying the requirements of Section~\ref{sec:llb} have this structure).

Let \(\H_{k, g, 2}\) denote the substack of twice pointed curves \((C, p, q) \in \M_{g,2}\) such that \(\O_C(p-q)\) has exact order \(k\).\footnote{In \cite[Definition 10.2]{larson.larson.vogt}, it was only required that $\O_C(p-q)$ has order dividing  \(k\). However, that space has multiple components, corresponding to the order of $\O_C(p - q)$, and we wish to work with the component where the order is $k$.}  This is irreducible in characteristic \(0\) or greater than \(k\) \cite[Appendix A]{aggarwal}.  Let \(\overline{\H}_{k, g, 2} \subset \overline{\M}_{g,2}\) denote the closure.  Let \(\overline{\H}_{k, g, 2}^{\smch} \subset \overline{\H}_{k, g, 2}\) (respectively, \(\overline{\H}_{k, g, 2}^{\ch} \subset \overline{\H}_{k, g, 2}\)) denote the open substack parameterizing chains of smooth (respectively, irreducible) curves where the two points \(p, q\) lie on (opposite) extremal components when \(C\) is not irreducible.  
By the theory of admissible covers, the curves \((C, p, q)\in \overline{\H}_{k, g, 2}^{\smch}\) have \(C = C^1 \cup_{p^1} \cdots \cup_{p^{n-1}} C^n\) a chain curve with a degree \(k\) map to a chain of \(n\) copies of \(\pp^1\) that is totally ramified at each of the nodes (i.e., \(\O_{C^i}(k(p^{i-1} - p^i)) \simeq \O_{C^i}\) for all \(i\), where we set $p^0 = p$ and $p^n = q$).

By \cite[Lemma 10.3]{larson.larson.vogt}, the locus \(\overline{\H}_{k, g, 2}^{\ch}\) (and hence \(\overline{\H}_{k, g, 2}^{\smch}\)) is smooth and the universal curve \(\mathcal{C}^{\smch}\) over \(\overline{\H}_{k, g, 2}^{\smch}\) is also smooth.  We write \(\P^{\smch} \to \overline{\H}_{k, g, 2}^{\smch}\) for the universal genus \(0\) chain curve that is the target of the degree \(k\) map from \(\C^{\smch}\).
The family \(\C^{\smch} \to \P^{\smch} \to \overline{\H}_{k, g, 2}^{\smch}\) together with one of the two sections \(\fq\) therefore satisfies all of the requirements of Section~\ref{sec:llb}.
We therefore have the \defi{universal locus of \(\lambda\)-positive limit line bundles}
\(W^\lambda(\mathcal{C}^{\smch}, \fq)\to \overline{\H}_{k, g, 2}^{\smch}\).  

Suppose that \(g = |\lambda|\).  Since \(W^\lambda(X, p^g)\) is a reduced set of points, the regeneration theorem for \(\lambda\)-positive line bundles (see \cite[Section 6 and Corollary 7.6]{larson.larson.vogt} for the case of splitting types and \cite[Section 4 and Corollary 4.7]{aggarwal} in general)
implies that \(W^{\lambda}(\C^{\smch})\)
is \'etale in a neighborhood of \([X,p^0, p^g]\) (as in \cite[Lemma 10.1]{larson.larson.vogt}).

To simplify notation in what follows, we will write \(W^\lambda(X) \colonequals W^\lambda(X, p^g)\) and \(W^\lambda(\C^{\smch}) \colonequals W^\lambda(\C^{\smch}, \fq)\), leaving the marked point implicit.

\section{Commutations in monodromy}\label{sec:g2}

The goal of this section is to prove that for all \(1 \leq i \leq g-1\) and \(2 \leq n \leq \lfloor k/2 \rfloor\), the commutation \(\sC_{i,n}\) is contained in \(\m(\lambda)\).

\subsection{Smoothing one node}
We first describe the irreducible components of the restriction of 
\[W^\lambda(\mathcal{C}^{\smch}) \subset \Pic^d(\C^{\smch}/\overline{\H}_{k, g, 2}^{\smch})\] 
to a certain substack \(\iota^i(\H_{k, 2, 2}) \hookrightarrow \overline{\H}_{k, g, 2}^{\smch}\).  Here, the map \(\iota^i \colon \H_{k, 2, 2} \to \overline{\H}_{k, g, 2}^{\smch}\) sends a twice marked genus \(2\) curve \((C, p , q)\) to the chain curve
\[E^1 \cup_{p^1} \cdots \cup_{p^{i-2}} E^{i-1} \cup_{p^{i-1}, p} C \cup_{q, p^{i+1}} E^{i+2} \cup_{p^{i+2}} \cdots \cup_{p^{g-1}} E^g, \]
obtained by gluing the curve \((C, p, q)\) in place of \((E^i \cup_{p^i} E^{i+1}, p^{i-1}, p^{i+1})\) in \(X\).  This corresponds to smoothing the node $p^i$ in $X$.

Let \(T\in \T^k(\lambda)\) and suppose that \(T[i] - T[i+1] \not\equiv \pm 1 \pmod{k}\).  Hence \(\sC_{i}T \neq T\).
In \cite[Section 10.2]{larson.larson.vogt} and \cite[Section 6]{aggarwal}, the authors define a substack
\[Y(i, T) \subset  W^\lambda(\mathcal{C}^{\smch})|_{\iota^i(\H_{k, 2, 2})}\]  of  degree \(2\) over \(\iota^i(\H_{k, 2, 2})\)
such that the fiber of the closure of \(Y(i, T)\) over \([X, p^0, p^g]\) consists exactly of \(L_T\) and \(L_{\sC_i T}\) (in \cite{larson.larson.vogt, aggarwal}, this is denoted \(Y_F(i,T)\)).
Meanwhile, the fiber of $Y(i,T)$ over \(\iota^i(C, p, q)\) consists of the limit line bundles \(L\) whose aspects \(L^{E^t}\) for \(t \not\in \{i, i+1\}\) are specified by the tableau \(T\) as in \eqref{eq:LTdef}, and such that 
\begin{equation}\label{eq:YiT}
    L^C \simeq \O_C((T[i]+i-1)p + (d - T[i]-i)q  +x) \simeq \O_C((T[i+1]+i-1)p + (d - T[i+1]-i)q + y),
\end{equation}
for points \(x, y \in C\) satisfying \(\O_C(x-y) \simeq \O_C((T[i+1] - T[i])(p-q))\). (There are two choices of $x,y \in C$ satisfying this condition. Indeed, if $\overline{x}$ denotes the conjugate of $x$ under the hyperelliptic involution, then $\O_C(\overline{y} - \overline{x}) \cong \O_C(x - y)$.)
Notice that the roles of $(T[i],x)$ and $(T[i+1], y)$ are symmetric in \eqref{eq:YiT}. From this, we see that $Y(i, T) = Y(i, \mathsf{C}_i T)$ as substacks of $W^\lambda(\C^{\smch})$.

We now suppose that \(T[i] - T[i+1] \equiv \pm 1 \pmod{k}\).  The following lemma allows us to define a substack \(Y(i,T) \subset  W^\lambda(\mathcal{C}^{\smch})|_{\iota^i(\H_{k, 2, 2})}\) in this case as well.

\begin{lem}\label{lem:pm1_lam_pos}
    Let \(T \in \mathcal{T}^k(\lambda)\) and suppose that \(T[i] - T[i+1] \equiv \pm 1 \pmod{k}\).
    Let \((C, p, q) \in \H_{k, 2, 2}\).  The 
    limit line bundle \(L\) on \(\iota^i(C, p,q)\) with \(L^{E^t} = L_T^t\) for \(t \not\in \{i, i+1\}\) and
    \begin{equation} \label{eq:LCdef}L^C \colonequals \begin{cases} \O_C((T[i] + i -1)p + (d- T[i] - i + 1)q) & :  \text{ if } T[i] - T[i+1] \equiv 1 \pmod{k}\\
    \omega_C((T[i] + i -1)p + (d- T[i] - i - 1)q) & :  \text{ if } T[i] - T[i+1] \equiv -1 \pmod{k},
    \end{cases}
    \end{equation}
    is \(\lambda\)-positive, and hence defines a point in \(W^\lambda(\iota^i(C))\).
\end{lem}

\begin{proof}
    We follow the strategy of \cite[Proof of Lemma 10.4]{larson.larson.vogt}.  Since \(L_T\) is a \(\lambda\)-positive limit line bundle of degree \(d\), it suffices to check that for all \(a, b \in \zz\),
    \begin{equation}\label{eq:h0cond}
        h^0(C, L^C(-ap - bq)) \geq f(a,b) \colonequals \min_{d^i + d^{i+1} = d} h^0(E^i \cup E^{i+1}, L^{E^i \cup E^{i+1}}_{(d^i, d^{i+1})}(-ap^{i-1} - bp^{i+1})).
    \end{equation}
    Because $\O_C(k(p-q))$ is trivial, the condition in \eqref{eq:h0cond} only depends on $(a, b)$ up to multiples of $(k, -k)$. In all cases below, the pair $(a, b)$ is also understood up to multiples of $(k, -k)$.
    First assume that \(a + b \geq d\). Using the degree distribution \((d^i, d^{i+1}) = (d-b, b)\), we see
    \begin{equation} \label{eq:fab1} f(a,b) \leq \begin{cases} 
    1 & : \text{ if } (a,b) = (T[i] +i - 1, d - T[i] - i +1), \text{ and}\\   & \qquad \qquad \qquad \qquad  T[i] - T[i+1] \equiv 1 \pmod{k},\\
    0 & : \text{ else.}
    \end{cases}
    \end{equation}
    Now assume that \(a + b  < d\). Using the degree distribution \((d-b-1, b+1)\), we see
    \begin{equation}\label{eq:fab2} f(a,b) \leq \begin{cases} 
    2 & : \text{ if } (a,b) = (T[i] +i - 1, d - T[i] - i -1), \text{ and} \\ & \qquad \qquad \qquad \quad T[i] - T[i+1] \equiv -1 \pmod{k},\\
    1 & : \text{ if } (a,b) = (T[i] + i - 1, d - T[i] - i),\\
    1 & : \text{ if } (a,b) = (T[i+1] + i - 1, d - T[i+1] - i),\\
    d - a - b - 1 & : \text{ else.}
    \end{cases}
    \end{equation}
    The condition \eqref{eq:h0cond} for \((a,b)\) falling into the last case in \eqref{eq:fab1} holds trivially, and for \((a,b)\) falling into the last case in \eqref{eq:fab2} holds by the Riemann--Roch theorem.
It remains to check that $L^C$ as defined in \eqref{eq:LCdef} satisfies \eqref{eq:h0cond} for $(a,b)$ in the first case of \eqref{eq:fab1} and the first three cases of \eqref{eq:fab2}.

    First suppose \(T[i] - T[i+1] \equiv 1 \pmod{k}\), so \(L^C \simeq \O_C((T[i] + i -1)p + (d- T[i] - i + 1)q)\). Then, for $(a,b)$ in the first case of \eqref{eq:fab1}, we have $L^C(-ap-bq) = \O_C$, so \eqref{eq:h0cond} is satisfied. The first case of \eqref{eq:fab2} does not occur. Finally, for $(a,b)$ in the middle two cases of \eqref{eq:fab2}, we have \(L^C(-ap-bq)\) is isomorphic to \(\O_C(q)\) and  \(\O_C(p)\) respectively in these cases, so again \eqref{eq:h0cond} is satisfied.

  Now suppose \(T[i] - T[i+1] \equiv -1 \pmod{k}\), so $L^C = \omega_C((T[i]+i-1)p + (d - T[i] - i - 1)q)$. The first case in \eqref{eq:fab1} does not occur. For $(a,b)$ in the first case of \eqref{eq:fab2}, we have $L^C(-ap-bq) = \omega_C$, so \eqref{eq:h0cond} is satisfied.
    For $(a,b)$ in the second two cases of \eqref{eq:fab2}, we have
    \(L^C(-ap-bq)\) is isomorphic to \(\omega_C(-q)\) and  \(\omega_C(-p)\) respectively, so again \eqref{eq:h0cond} is satisfied.
\end{proof}

When \(T[i] - T[i+1] \equiv \pm 1 \pmod{k}\), the definition of \(L^C\) from Lemma~\ref{lem:pm1_lam_pos} produces a substack \(Y(i,T)\) of \( \W^\lambda(\mathcal{C}^{\smch})|_{\iota^i(\H_{k, 2, 2})}\), which is evidently degree \(1\) over \(\iota^i(\H_{k, 2, 2})\).  Limiting to \([X, p^0, p^g]\), we obtain a \(\lambda\)-positive limit line bundle on \([X, p^0, p^g]\) whose aspects agree with \(L_T\) for \(t \not\in \{i, i+1\}\).  By the classification of \(\lambda\)-positive limit line bundles on \([X,p^g]\) as recalled in Section~\ref{sec:X}, this limit line bundle is of the form \(L_{T'}\) for some \(k\)-core tableau \(T' \in \mathcal{T}^k(\lambda)\).  Since \(T\) and \(T'\) must agree except possibly for the symbols \(i\) and \(i+1\), and \(i\) and \(i+1\) cannot commute in \(T\) by hypothesis, we must have \(T = T'\).  Hence the fiber of the closure of \(Y(i,T)\) over \([X, p^0, p^g]\) corresponds to \(T\).

Ranging over all possible \(T\in \mathcal{T}^k(\lambda)\), we obtain a substack
\begin{equation} \label{eq:Yidef} \mathcal{Y}_i \colonequals \bigcup_{T \in \mathcal{T}^k(\lambda)/\sC_i} Y(i, T) \subset  W^\lambda(\mathcal{C}^{\smch})|_{\iota^i(\H_{k, 2, 2})}.
\end{equation}
Here, the union runs over equivalence classes in $\mathcal{T}^k(\lambda)$ for the equivalence relation $T \sim \mathsf{C}_i T$. 
Moreover, the fiber of the closure of $\mathcal{Y}_i$ over $[X,p^0, p^g]$ is $W^\lambda(X)$.

As noted in \cite[Section 10.2]{larson.larson.vogt}, the injection \(Y(i, T) \hookrightarrow  W^\lambda(\mathcal{C}^{\smch})|_{\iota^i(\H_{k, 2, 2})}\) depends on both \(i\) and \(T\) since the aspect \(L^C\) in \eqref{eq:YiT} does.  However, the stack \(Y(i, T)\) itself and the double cover map \(Y(i, T) \to \iota^i(\H_{k, 2, 2}) \simeq \H_{k, 2, 2}\) depend only on the difference \(n \colonequals T[i+1] - T[i]\) up to sign and modulo \(k\), as we now explain. Indeed, as we have already observed $Y(i, T) = Y(i, \mathsf{C}_i T)$, so the stack is independent of the sign of $n$. Moreover, as
the condition that \(\O_C(x- y) = \O_C(n(p-q))\) 
depends only on $n$ modulo $k$, we see that $(x, y)$ only depends on $n$ modulo $k$.

We therefore write \(Y(n) \to \H_{k, 2, 2}\) for this stack, which, for \((C, p, q) \in \H_{k, 2, 2}\) and \(n \not\equiv 0, \pm 1 \pmod{k}\), parameterizes pairs of points \((x, y) \in C \times C\) such that \(\O_C(x-y) \simeq \O_C(n(p-q))\) (in \cite{larson.larson.vogt}, this is denoted \(Y_F(n)\)).  The definition of \(Y(n) \to \H_{k, 2, 2}\) naturally extends to the closure \(\overline{Y}(n) \to \overline{\H}_{k, 2, 2}^{\ch}\).

\subsection{Fiber products of double covers}

We first prove two general results on the irreducibility of fiber products of branched covers.
Recall that the \defi{branch locus} of a generically finite map is the complement of the largest open over which the map is finite \'etale.

\begin{lem}\label{lem:fiberdouble}
Suppose $Y \to H$ is a double cover and $Y' \to H$ is a generically finite cover with $Y'$ irreducible and $H$ smooth. If the branch divisor of $Y \to H$ has a reduced component which is not contained in the branch locus of $Y' \to H$, then $Y \times_H Y'$ is irreducible.
\end{lem}
\begin{proof}
We have that $Y\times_H Y' \to Y'$ is a double cover with branch divisor given by the pullback of $\mathrm{Br}(Y)$ to $Y'$. If $\mathrm{Br}(Y)$ has a reduced component which is not contained in the branch locus of $Y'$, then its pullback to $Y'$ also has a reduced component. Any double cover of an irreducible base with a branch divisor having a reduced component is irreducible.
\end{proof}

We will also need the following general result on iterated fiber products of double covers. Let \(Y \to H\) be an irreducible double cover and write \(y \mapsto \overline{y}\) for the cover involution.
The self-fiber product $Y \times_H Y$ consists of two components, each isomorphic to $Y$.
Hence, inducting on $r$, the \(r\)-fold self fiber product \(Y \times_H \cdots \times_H Y \to H\) has \(2^{r-1}\) irreducible components, each isomorphic to \(Y \to H\).
Given points \(y_1, \dots, y_r\) with all \(y_i\) contained in the same smooth fiber of \(Y \to H\), we get a tuple \((y_1, \dots, y_r) \in Y \times_H \cdots \times_H Y\) in the \(r\)-fold fiber product.  We write \(\overline{(y_1, \dots, y_r)}\) for the unique other point in the same component of the \(r\)-fold fiber product \(Y \times_H \cdots \times_H  Y \to H\) in the same fiber over \(H\) as \((y_1, \ldots, y_r)\).

\begin{lem}\label{lem:cover_inv}
We have
     \(\overline{(y_1, \dots, y_r)} = (\overline{y}_1, \dots, \overline{y}_r)\).
\end{lem}
\begin{proof}
The case $r = 1$ is immediate.  Since every component of \(Y \times_H \cdots \times_H Y \to H\) is isomorphic to \(Y \to H\) it suffices to treat the \(r=2\) case by induction.
When $r = 2$, we have $Y \times_H Y$ is a double cover of $Y$ branched over the preimage of the branch divisor of $Y \to H$. In particular, the branch divisor of $Y \times_H Y \to Y$ is nonreduced. Thus, the local equation for $Y \times_H Y \to Y$ has the form $a^2 - b^2 = 0$, which factors as $(a - b)(a + b)$. From this, we see that $Y \times_H Y$ has two components, each isomorphic to $Y$. Given this factorization, one component is the diagonal, i.e., points of the form $(y, y)$, and the other component consists of pairs $(y, \overline{y})$. Observe that $(y, y)$ and $(\overline{y}, \overline{y}) = \overline{(y,y)}$
lie in the same component,
and $(y, \overline{y})$ and $(\overline{y}, y) = \overline{(y, \overline{y})}$ are also in the same component, as claimed.
\end{proof}

In order to study fiber products of the $Y(n) \to \H_{k,2,2}$, we will consider the pullbacks of their closures $\overline{Y}(n)$
 along 
the locus \(\R_2 \to \overline{\H}_{k, 2, 2}^{\ch}\) considered in \cite[Section 10.4]{larson.larson.vogt}.  
More precisely, let \(\zeta\) be a primitive \(k\)th root of unity.
We define \(\R_2\) to be the open subscheme of \[\Sym^2\pp^1 = \{(r_1, r_2) \in \pp^1 \times \pp^1 \}/S_2 \] 
    defined by the conditions $r_1 \neq r_2$ and $r_i \neq 0, \infty$ and $r_i \neq \zeta r_j$ for $1 \leq i, j \leq 2$. The map $\R_2 \to \overline{\H}_{k, 2, 2}^{\ch}$ is defined by 
    gluing \(r_1\) to \(\zeta r_1\) and \(r_2\) to \(\zeta r_2\) and taking marked points \(p=0, q= \infty\).

\begin{center}
\begin{tikzpicture}[scale=1.3]
\filldraw (0, 1) circle[radius=0.03];
\filldraw (4, 1) circle[radius=0.03];
\draw (0, 1.15) node{$p = 0$};
\draw (4, 1.15) node{$q = \infty$};
\draw (0.7, 0.67) node{$r_1$};
\draw (1.4, 0.67) node{$r_1 \zeta$};
\draw (2.7, 0.67) node{$r_2$};
\draw (3.4, 0.67) node{$r_2 \zeta$};
\draw (0, 1) .. controls (1, 1) and (2, 0) .. (1, 0);
\draw (2, 1) .. controls (1, 1) and (0, 0) .. (1, 0);
\draw (2, 1) .. controls (3, 1) and (4, 0) .. (3, 0);
\draw (4, 1) .. controls (3, 1) and (2, 0) .. (3, 0);
\end{tikzpicture}
\end{center}

\begin{lemma} \label{lem:branchYn}
Fix some $n \neq 0, \pm 1 \pmod k$.
Suppose $Z$ is any irreducible component of a multi-fold fiber product of the covers $Y(m)$ for $m \neq 0, \pm 1, \pm n \pmod k$ dominating $\H_{k,2,2}$. Then $Z \times_{\H_{k,2,2}} Y(n)$ has a unique irreducible component dominating $\H_{k,2,2}$.
\end{lemma}
\begin{proof}
Let $\overline{Z}$ be the closure of $Z$ over $\overline{\H}_{k,2,2}^{\ch}$, which is an
irreducible component of a multi-fold fiber product of the covers $\overline{Y}(m)$ for $m \neq 0, \pm 1, \pm n \pmod k$.
It suffices to prove that $\overline{Z} \times_{\overline{\H}^{\ch}_{k,2,2}} \overline{Y}(n)$ has a unique irreducible component dominating 
$\overline{\H}^{\ch}_{k,2,2}$. 
To prove this, we will restrict to the locus $R_2 \to \overline{\H}^{\ch}_{k,2,2}$.

By \cite[Proposition 10.6]{larson.larson.vogt}, the map $\overline{Y}(n) \to \overline{\H}^{\ch}_{k,2,2}$ is finite flat over an open containing $\H_{k,2,2}$ and $R_2$.  Furthermore, it is \'etale over a general point in \(R_2\) by the nonvanishing of the discriminant \eqref{eq:branchYn}.
We claim that it suffices to show that for any irreducible component $Z'$ of the restriction of $\overline{Z}$ to $R_2$,
the fiber product $\overline{Y}(n)|_{R_2} \times_{R_2} Z'$ has a unique component dominating $R_2$. Indeed, if $\overline{Y}(n)\times_{\overline{\H}_{k,2,2}^{\ch}} \overline{Z}$ had more than one dominating component, each would generically be a section over $Z$, and so for every $Z' \subset Z|_{R_2}$, the fiber product $\overline{Y}(n)|_{R_2} \times_{R_2} Z'$
would also have more than one dominating component.

In \cite[Section 10.4]{larson.larson.vogt}, the map \(\overline{Y}(n)|_{\R_2} \to \R_2\) is explicitly computed in coordinates, which we now recall.  Let \(e_1 = r_1 + r_2\) and \(e_2 = r_1r_2\) be the elementary symmetric functions of \(r_1\) and \(r_2\), which give coordinates on \(\mathbb{A}^2 \subset \Sym^2 \pp^1\).  The fiber of \(\overline{Y}(n)|_{R_2}\) over \((e_1, e_2) \in R_2\) is given by the points \(x\) satisfying
    \begin{equation}\label{eq:Yn}
        (\zeta^{n+1}-1)x^2 + (\zeta - \zeta^{n+1})e_1 x + (\zeta^{n+1} - \zeta^2)e_2 = 0.
    \end{equation}
    
Let $\mathcal{Y}(n) \to \mathbb{A}^2 \supset R_2$ be the degree $2$ cover defined by \eqref{eq:Yn}. Since the uniqueness of a dominating component of the fiber product of these double covers is a birational invariant, it suffices to prove that the fiber product of $\mathcal{Y}(n)$ with an irreducible component of a multi-fold fiber product of $\mathcal{Y}(m)$ is irreducible. The branch divisor of any irreducible component of a multi-fold fiber product of $\mathcal{Y}(m)$ is contained in the union of the branch divisors $\mathcal{B}_m \subset \mathbb{A}^2$ of $\mathcal{Y}(m) \to \mathbb{A}^2$. Therefore, by Lemma \ref{lem:fiberdouble}, it suffices to show that $\mathcal{B}_n$ has a reduced component which is not contained in the union of the $\mathcal{B}_m$ for $m \neq \pm n \pmod k$.

    The branch divisor $\mathcal{B}_n$ is specified by the vanishing of the discriminant of the quadratic equation \eqref{eq:Yn}:
    \begin{equation}\label{eq:branchYn}
        (\zeta - \zeta^{n+1})^2e_1^2 - 4(\zeta^{n+1}-1)(\zeta^{n+1} - \zeta^2)e_2 = 0.
    \end{equation}
    Since $n \not\equiv \pm 1\pmod k$, the coefficient of $e_2$ in \eqref{eq:branchYn} is non-zero, so we see that $\mathcal{B}_n$ is reduced and irreducible.

    Substitute \(\alpha\) for \(\zeta^n\) in \eqref{eq:branchYn} to obtain:
    \begin{equation}\label{eq:branchYnalpha}
        (\zeta - \zeta\alpha)^2e_1^2 - 4(\zeta\alpha-1)(\zeta\alpha - \zeta^2)e_2 = 0.
    \end{equation}
    Equation~\eqref{eq:branchYnalpha} is quadratic in \(\alpha\), and, therefore,  is satisfied by at most two values of \(\alpha\) in the ground field for each \((e_1, e_2) \neq (0,0)\).  For \((e_1, e_2)\) in $\mathcal{B}_n$, one such value is \(\alpha = \zeta^n\).  Since we have
    \begin{align*}
        \zeta^{2n} \cdot \Big((\zeta - \zeta^{-n+1})^2e_1^2 - 4(\zeta^{-n+1}-1)&(\zeta^{-n+1} - \zeta^2)e_2 \Big)\\
        &= (\zeta^{n+1} - \zeta)^2e_1^2 - 4(\zeta-\zeta^n)(\zeta - \zeta^{n+2})e_2 \\
        &= (\zeta - \zeta^{n+1})^2e_1^2 - 4(\zeta^{n+1}-\zeta^2)(\zeta^{n+1} - 1)e_2,
    \end{align*}
    for $(e_1, e_2) \in \mathcal{B}_n$, the other such value is \(\alpha = \zeta^{-n}\).  Since \(\zeta\) is a primitive \(k\)th root of unity, $\mathcal{B}_n$ and $\mathcal{B}_m$ can only meet away from \((0,0)\) if \(n \equiv \pm m \pmod{k}\).  Hence \(\mathcal{B}_n\) is not contained in the union of the \(\mathcal{B}_m\) for \(m \not\equiv \pm n \pmod{k}\).
\end{proof}

\subsection{Proof that $\mathsf{C}_{i,n} \in \m(\lambda)$}\label{sec:proof_comb_mon}
Fix $i$ and $n$. 
Let us label $\mathcal{T}^k(\lambda) = \{T_1, \ldots, T_N\}$ so that $T_j[i] - T_j[i+1] = \pm n \pmod k$ for $1 \leq j \leq r$ and $T_j[i] - T_j[i+1] \neq \pm n \pmod k$ for $j > r$.
With this set up, we have
\[(\sC_{i,n}T_1, \dots, \sC_{i,n} T_N) = (\sC_{i,n}T_1, \dots, \sC_{i,n} T_r, T_{r+1}, \ldots, T_N).\]
As explained at the start of Section \ref{sec:outline}, to show that $\mathsf{C}_{i,n} \in \m(\lambda)$, it suffices to show that \((T_1, \dots, T_N)\) and \((\sC_{i,n}T_1, \dots, \sC_{i,n} T_N) = (\sC_{i,n} T_1, \ldots, \mathsf{C}_{i,n} T_r, T_{r+1}, \ldots, T_N)\) lie in the same irreducible component of the $N$-fold fiber product \(\overline{\W}^\lambda \times_{\overline{\H}_g} \cdots \times_{\overline{\H}_g} \overline{\W}^\lambda\), where \(\overline{\W}^\lambda \colonequals W^\lambda(\C^{\smch})\) and \(\overline{\H_g} \colonequals \overline{\H}_{k, g, 2}^{\smch}\). 

We will establish this after pulling back along the map $\overline{\iota}^i \colon \overline{\H}_2 = \overline{\H}_{k,2,2}^{\smch} \to \overline{\H}_g$, defined by extending $\iota^i$ to its boundary, so that the image contains $[X, p^0, p^g]$.
By \eqref{eq:Yidef}, it suffices to show that $(T_1, \ldots, T_N)$ and  \((\sC_{i,n} T_1, \ldots, \mathsf{C}_{i,n} T_r, T_{r+1}, \ldots, T_N)\) lie in the same irreducible component of 
\[\overline{\mathcal{Y}}_i \times_{\bar{\iota}^i(\overline{\H}_2)} \cdots \times_{\bar{\iota}^i(\overline{\H}_2)} \overline{\mathcal{Y}}_i = \bigcup_{(A_1, \dots, A_N) \in (\mathcal{T}^k(\lambda)/\sC_i)^N} \overline{Y}(i, A_1) \times_{\bar{\iota}^i(\overline{\H}_2)} \cdots \times_{\bar{\iota}^i(\overline{\H}_2)} \overline{Y}(i, A_N). \]
Note that \((T_1, \dots, T_N)\) lies in the term \(\overline{Y}(i, T_1) \times_{\overline{\H}_2} \cdots \times_{\overline{\H}_2} \overline{Y}(i, T_N)\) above, so it suffices to study this term:
%For \(j > r\), let \(m_j \colonequals T_j[i+1] - T_j[i]\), so that
\begin{align}
\overline{Y}(i, T_1) \times_{\bar{\iota}^i(\overline{\H}_2)} \cdots \times_{\bar{\iota}^i(\overline{\H}_2)} \overline{Y}(i, T_N)  = \prod_{j=1}^r \overline{Y}(i,T_j) \times_{\bar{\iota}^i(\overline{\H}_2)} \prod_{j > r} \overline{Y}(i, T_j), \label{eq:Yprod}
\end{align}
where all products are fiber products over $\bar{\iota}^i(\overline{\H}_2)$ in the righthand side of \eqref{eq:Yprod}.

We have \((T_1, \dots, T_r)\) is a point of the first term  $\prod_{j=1}^r \overline{Y}(i, T_j)$ above.
The double cover \(\overline{Y}(i,T_j) \to \bar{\iota}^i(\overline{\H}_{2})\) is irreducible by \cite[Section 10.4]{larson.larson.vogt} and the cover involution sends \(T_j \mapsto \sC_{i,n}T_j\).
By Lemma~\ref{lem:cover_inv}, the points \((T_1, \dots, T_r)\) and \((\sC_{i,n} T_1, \dots, \sC_{i,n} T_r)\) are exactly the two points in the fiber over \([X, p^0, p^g] \in \bar{\iota}^i(\overline{\H}_{2})\) in the unique irreducible component \(\overline{Y}^\circ\) of \(\prod_{j=1}^r \overline{Y}(i, T_j)\) containing \((T_1, \dots, T_r)\).  
Let $\overline{Y}'$ be the irreducible component of $\prod_{j > r} \overline{Y}(i, T_j)$ containing $(T_{r+1},\ldots, T_N)$.

To see that the two points  $(T_1, \ldots, T_r, T_{r+1}, \ldots, T_N)$ and $(\mathsf{C}_{i,n} T_1, \ldots, \mathsf{C}_{i,n} T_r, T_{r+1}, \ldots, T_N)$ over $[X, p^0, p^g]$ inside $\overline{Y}^\circ \times_{\bar{\iota}^i(\overline{\H}_2)} \overline{Y}'$  lie in the same irreducible component, it suffices to show that 
$\overline{Y}^\circ \times_{\bar{\iota}^i(\overline{\H}_2)} \overline{Y}'$ has a unique irreducible component dominating the base. This follows from Lemma~\ref{lem:branchYn}. \qed

\section{Braids in monodromy}\label{sec:g3}

In this section we will show that for all \(1 \leq i \leq g-2\), the braid \(\sB_i\) is contained in \(\m(\lambda)\).

\subsection{Smoothing two nodes}
We first describe the restriction of 
\[\W^\lambda(\mathcal{C}^{\smch}) \subset \Pic^d(\C^{\smch}/\overline{\H}_{k, g, 2}^{\smch}) \] 
to a substack \(\jmath^i \colon \H_{k, 3, 2} \to \overline{\H}^{\smch}_{k, g, 2}\).  The map \(\jmath^i \colon \H_{k, 3, 2} \to \overline{\H}_{k, g, 2}^{\smch}\) sends a twice marked genus \(3\) curve \((C, p , q)\) to the chain curve
\[E_1 \cup_{p^1} \cdots \cup_{p^{i-2}} E^{i-1} \cup_{p^{i-1}, p} C \cup_{q, p^{i+2}} E^{i+3} \cup_{p^{i+3}} \cdots \cup_{p^{g-1}} E^g, \]
obtained by gluing the curve \((C, p, q)\) in place of \((E^i \cup_{p^i} E^{i+1} \cup_{p^{i+1}} E^{i+2}, p^{i-1}, p^{i+2})\) in \(X\).  This family corresponds to smoothing the nodes $p^i$ and $p^{i+1}$. We write $\overline{\jmath}^i \colon \overline{\H}_{k,3,2}^{\smch} \to \overline{\H}_{k,g,2}^{\smch}$ for the extension of $\jmath^i$ to the boundary.

Let $T\in \mathcal{T}^k(\lambda)$.  Depending on the relative values of \(T[i], T[i+1], T[i+2]\), there are different numbers of tableaux \(T' \in \mathcal{T}^k(\lambda)\) that agree with \(T\) outside of the positions of \(i, i+1, i+2\):
\begin{enumerate}
    \item If \(T[i+1] = T[i] \pm 1\) and \(T[i+2] = T[i] \pm 2\): \(T' = T\),
    \item[(2a)] If \(T[i+1] = T[i] \pm 1\) and \(T[i+2] = T[i]\): \(T' = T\) or \(\sB_iT\),
    \item[(2b)] If \(k \geq 4\) and \(T[i+1] = T[i]\pm 2\) and \(T[i+2] = T[i] \pm 1\): \(T' = T\) or \(\sC_i T\),
    \item[(2c)] If \(k \geq 4\) and \(T[i+1] = T[i] \pm 1\) and \(T[i+2] = T[i] \mp 1\): \(T' = T\) or \(\sC_{i+1} T\),
    \item[(3a)] If \(T[i] = T[i+2] \pm1\) and \(|T[i] - T[i+1]|, |T[i+1] - T[i+2]| \geq 2\): 
    
    \(T' = T, \sC_i T,\) or \(\sC_{i+1} T\),
    \item[(3b)] If \(T[i+1] = T[i+2] \pm1\) and \(|T[i] - T[i+1]|, |T[i] - T[i+2]| \geq 2\): 
    
    \(T' = T, \sC_i T,\) or \(\sC_{i+1}\sC_i T\),
    \item[(3c)] If \(T[i] = T[i+1] \pm1\) and \(|T[i] - T[i+2]|, |T[i+1] - T[i+2]| \geq 2\):
    
    \(T' = T, \sC_{i+1} T,\) or \(\sC_i\sC_{i+1} T\),
    \item[(6)] If \(|T[i] - T[i+1]|, |T[i] - T[i+2]|, |T[i+1] - T[i+2]| \geq 2\): 
    
    \(T' = T, \sC_i T, \sC_{i+1}T, \sC_{i+1}\sC_{i}T\), \(\sC_i\sC_{i+1} T\) or \(\sC_i\sC_{i+1}\sC_{i} T = \sC_{i+1}\sC_{i}\sC_{i+1} T\)
\end{enumerate}

Above, when we write $|T[i] - T[j]| \geq 2$, we mean that their difference modulo $k$ is not $0, \pm 1$. Therefore in cases (3a) -- (6), we must also have $k \geq 4$.

The following builds off \cite[Lemma 10.5]{larson.larson.vogt} to describe limit line bundles in \(W^\lambda(\jmath^i(C))\) that agree with \(L_T\) away from \(C\).

\begin{lem}\label{lem:llb_g3}
    Let \(T \in \mathcal{T}^k(\lambda)\) and let \((C, p, q) \in \H_{k, 3, 2}\) be a smooth genus \(3\) curve.  In each of the following cases, the limit line bundle \(L\) on \(\jmath^i(C, p, q)\) with \(L^{E^t} = L_T^t\) for \(t \not\in \{i, i+1, i+2\}\) and \(L^C\) specified below is \(\lambda\)-positive:
    \begin{enumerate}
        \nameditem{1}{it:llb_1} If \(T[i+1] = T[i] \pm 1\) and \(T[i+2] = T[i] \pm 2\):
        \[L^C = \begin{cases} \omega_C((T[i]+i-1)p + (d - T[i]-i-3)q) & : \ T[i+1] = T[i] + 1 \\
        \O_C((T[i]+i-1)p + (d - T[i]-i+1)q) & : \ T[i+1] = T[i] - 1. \end{cases}\]
        \nameditem{2a}{it:llb_2a} If \(T[i+1] = T[i] \pm 1\) and \(T[i+2] = T[i]\):
        \[L^C = \begin{cases} \O_C((T[i]+i)p + (d- T[i]-i-1)q + z) & : \  T[i+1] = T[i] + 1 \\ \O_C((T[i]+i-1)p + (d- T[i]-i)q +z) & : \  T[i+1] = T[i] - 1, \end{cases}\]
        where \(z \in \{x,y\}\), and \(p + q + x + y \sim K_C\).
        \nameditem{2b}{it:llb_2b} If \(k \geq 4\) and \(T[i+1] = T[i]\pm 2\) and \(T[i+2] = T[i] \pm 1\):
        \[L^C = \O_C((T[i+2]+i)p + (d- T[i+2]-i-1)q +z),\]
        where \(z \in \{x,y\}\), and \(2p + x + y \sim K_C\).
        \nameditem{2c}{it:llb_2c} If \(k \geq 4\) and \(T[i+1] = T[i] \pm 1\) and \(T[i+2] = T[i] \mp 1\):
        \[L^C = \O_C((T[i]+i-1)p + (d- T[i]-i)q +z),\]
        where \(z \in \{x,y\}\), and \(2q + x + y \sim K_C\).
        \nameditem{3}{it:llb_3} If \(\{j, \ell, m\} = \{i, i+1, i+2\}\), and \(\ell \geq m\), and \(T[\ell] = T[m] \pm 1\), and \(|T[j]-T[\ell]|, |T[j] - T[m]| \geq 2\):
        \[L^C = \begin{cases}
            \omega_C((T[m] + i-1)p + (d- T[m] - i-2)q - x) & : \  T[\ell] = T[m] + 1, \\
            \O_C((T[m] + i-1)p + (d- T[m] - i)q + x) & : \  T[\ell] = T[m] - 1, 
        \end{cases}\]
        where \(h^0(\omega_C(n(p-q)-q - x)) \geq 1\) and \(n = \pm(T[m] - T[j])\).
        \nameditem{6}{it:llb_6} If \(|T[i] -T[i+1]|, |T[i] - T[i+2]|, |T[i+1] - T[i+2]| \geq 2\):
        \begin{align*}
            L^C &= \O_C((T[i]+i-1)p + (d - T[i]-i-1)q + x_1 +y_1), \\
            &= \O_C((T[i+1]+i-1)p + (d - T[i+1]-i-1)q + x_2 +y_2), \\
            &= \O_C((T[i+2]+i-1)p + (d - T[i+2]-i-1)q + x_3 +y_3),
        \end{align*}
        where \(\O_C(x_1 + y_1 - (x_2 + y_2))\simeq \O_C(n(p-q))\) and \(\O_C(x_1 + y_1 - (x_3 + y_3))\simeq \O_C(m(p-q))\) with \(n \colonequals T[i+1] - T[i]\) and \(m  \colonequals T[i+2] - T[i]\).
    \end{enumerate}
\end{lem}
\begin{remark}\label{rem:case3_n}
    In case~\eqref{it:llb_3}, the requirements that \(T[\ell] = T[m] \pm 1\), and \(|T[j]-T[\ell]|, |T[j] - T[m]| \geq 2\) for \(\ell \geq m\) constrains \(n \colonequals \pm(T[m] - T[j])\).  By assumption, \(n \neq 0, \pm 1\).  But furthermore, we claim that \(n \neq -2\).  Indeed, if \(T[\ell] - T[m] = \pm 1\) and \(T[m] - T[j] = \mp 2\), then \(|T[\ell] - T[j]| = 1\).
\end{remark}

\begin{proof}
    We follow the same strategy as in Lemma~\ref{lem:pm1_lam_pos}.
    For \(d\) the degree of the limit line bundle, define
   \[f(a,b) \colonequals \min_{d^i + d^{i+1} + d^{i+2} = d} h^0(E^i \cup E^{i+1} \cup E^{i+2}, L^{E^i \cup E^{i+1} \cup E^{i+2}}_{(d^i, d^{i+1}, d^{i+2})}(-ap^{i-1} - bp^{i+2})).\] 
    Since \(L_T\) is \(\lambda\)-positive, it suffices to check that for all \(a, b \in \zz\), \(h^0(C, L^C(-ap - bq)) \geq f(a,b)\). 
    As in Lemma~\ref{lem:pm1_lam_pos}, this condition only depends on \((a,b)\) up to multiples of \((k, -k)\).

    First assume that \(a + b \geq d-1\).  By considering the degree distribution \((a, d-a-b, b)\) we see that
    \begin{equation}\label{eq:fab_geq_d-1}
    f(a,b) \leq \begin{cases} 1 & : \text{ if } (a,b) = (T[i]+i - 1, d - T[i] - i + 1), \text{ and} \\ & \qquad \qquad \qquad \qquad T[i+1] = T[i]-1, T[i+2] = T[i] - 2, \\
    1 & : \text{ if } (a,b) = (T[i]+i - 1, d - T[i] - i ), \text{ and} \\ & \qquad \qquad \qquad \qquad T[i+2] = T[i]-1, \text{ or } T[i+1] = T[i] - 1 \\
    1 & : \text{ if } (a,b) = (T[i+1]+i - 1, d - T[i+1] - i ), \text{ and} \\ & \qquad \qquad \qquad \qquad T[i+2] = T[i+1]-1, \\
    0 & : \text{ else.}
    \end{cases} \end{equation}
    If \(a + b \leq d-2\), considering the degree distribution \((a+1, d-a-b-2, b+1)\) (as well as \((a, d-a-b-1, b+1)\) and \((a+1, d-a -b-1, b)\) when $T[i]= T[i+2]$), 
    \begin{equation}\label{eq:fab_leq_d-2}
    f(a,b) \leq \begin{cases} 1 & : \text{ if } (a,b) = (T[i]+i - 1, d - T[i] - i -1), \\
    1 & : \text{ if } (a,b) = (T[i+1]+i - 1, d - T[i+1] - i -1), \\
    1 & : \text{ if } (a,b) = (T[i+2]+i - 1, d - T[i+2] - i -1), \\
    2 & : \text{ if } (a,b) = (T[i]+i - 1, d - T[i] - i-2 ), \text{ and} \\ & \qquad \qquad \qquad  T[i+2] = T[i]+1, \text{ or } T[i+1] = T[i] + 1 \\
    2 & : \text{ if } (a,b) = (T[i+1]+i - 1, d - T[i+1] - i -2), \text{ and} \\ & \qquad \qquad  \qquad T[i+2] = T[i+1]+1, \\
    3 & : \text{ if } (a,b) = (T[i]+i - 1, d - T[i] - i -3), \text{ and} \\ & \qquad \qquad \qquad  T[i+1] = T[i]+1, T[i+2] = T[i] + 2, \\
    d-a-b-2 & : \text{ else.}
    \end{cases}\end{equation}
    We check that each of the line bundles \(L^C\) in the statement of the lemma satisfies that \(h^0(C, L^C(-ap-bq))\) is at least the upper bounds on \(f(a,b)\) given in~\eqref{eq:fab_geq_d-1} and~\eqref{eq:fab_leq_d-2}.  The last conditions in both ~\eqref{eq:fab_geq_d-1} and~\eqref{eq:fab_leq_d-2} are always satisfied (in the second case, by the Riemann--Roch theorem).
    \begin{enumerate}
        \item First assume that \(T[i+1] = T[i] + 1\) and $T[i+2] = T[i] + 2$. This bundle satisfies the second to last condition in~\eqref{eq:fab_leq_d-2} by construction.  It satisfies the conditions for the remaining lines of~\eqref{eq:fab_leq_d-2} since subtracting a point drops the dimension of the space of global sections by at most \(1\).
        If \(k=3\), then, using Riemann--Roch and Serre duality, it also satisfies the second line of~\eqref{eq:fab_geq_d-1}, since the bundle \(L^C(-ap-bq)\) is \(\omega_C(-3q) = \omega_C(-kq)\) and \(h^0(\O_C(kq)) = 2\).
        Now assume that \(T[i+1] = T[i] - 1\) and $T[i+2]= T[i] - 2$. This bundle satisfies the condition for the first line of~\eqref{eq:fab_geq_d-1} by construction.  It satisfies the conditions for the second and third lines of~\eqref{eq:fab_geq_d-1}, since, in these cases, the bundle \(L^C(-ap-bq)\) is \(\O_C(q)\) or \(\O_C(p)\) respectively.  
        Similarly, it satisfies the conditions for the first three lines of~\eqref{eq:fab_leq_d-2}, since, in these cases, the bundle \(L^C(-ap-bq)\) is \(\O_C(2q)\), \(\O_C(p+q)\), or \(\O_C(2p)\), respectively.
        Finally, if \(k=3\), it satisfies the fourth line of~\eqref{eq:fab_leq_d-2} since the bundle \(L^C(-ap-bq)\) is \(\O_C(3q) = \O_C(kq)\) and \(h^0(\O_C(kq)) = 2\).

        \item[(2a)] The case \(T[i+1] = T[i] + 1\) was proved in \cite[Lemma 10.5]{larson.larson.vogt}.  Assume that \(T[i+1] = T[i] - 1\).  Then \(L^C\) satisfies the condition for the second line of~\eqref{eq:fab_geq_d-1}, since, \(L^C(-ap-bq) = \O_C(z)\) in that case.  Furthermore, it satisfies the condition for the fifth line of~\eqref{eq:fab_leq_d-2}, since, \(L^C(-ap-bq) = \O_C(p+q+z) \simeq \omega_C(-z')\) where $\{z,z'\} = \{x,y\}$.  It satisfies the conditions for the first three lines since subtracting a point drops the dimension of the space of global sections by at most \(1\).
        
        \item[(2b)] First assume that \(T[i+1] = T[i]+2\) and \(T[i+2] = T[i]+1 = T[i+1]-1\).  Since \(T[i+2] = T[i+1]-1\), this satisfies the condition for the third line of~\eqref{eq:fab_geq_d-1}.  Similarly it satisfies the condition from the fourth line of~\eqref{eq:fab_leq_d-2}, since, in this case, \(L^C(-ap-bq) = \O_C(2p + z) \simeq \omega_C(-z')\), where \(\{z, z'\} = \{x, y\}\).  The first and third line of \eqref{eq:fab_leq_d-2} follow from this, since subtracting a point drops the dimension of the space of global sections by at most $1$.  The second line of \eqref{eq:fab_leq_d-2} follows, since in that case, $L^C(-a p - bq) = \O_C(q + z)$. The case \(T[i+1] = T[i]-2\) and \(T[i+2] = T[i]-1 = T[i+1] + 1\) is similar. It satisfies the conditions from the second line of~\eqref{eq:fab_geq_d-1}, in which case $L^C(-ap - bq) = \O_C(z)$. It satisfies the conditions for the fifth line of~\eqref{eq:fab_leq_d-2}, since in this case, $L^C(-ap -bq) = \O_C(2p + z) \cong \omega_C( - z')$, where $\{z,z'\} = \{x,y\}$. The second and third lines of \eqref{eq:fab_leq_d-2} follow from this one. The first line of \eqref{eq:fab_leq_d-2} follows because in this case $L^C(-ap - bq) = \O_C(q + z)$.
        
        \item[(2c)] In these cases, the bundle satisfies the conditions from the second line of~\eqref{eq:fab_geq_d-1} and from the fourth line of~\eqref{eq:fab_leq_d-2} by construction. The first three lines of \eqref{eq:fab_leq_d-2} follow from their relationship with the fourth line, or by direct inspection. 
        
        \item[(3)] First, assume that for \(\ell \geq m\), we have \(T[\ell] = T[m] - 1\).  Then, by construction, \(L^C\) satisfies the condition from line \(2\) or \(3\) of~\eqref{eq:fab_geq_d-1} (depending on if \(m=i\) or \(i+1\)).  The only other condition that does not follow automatically is the condition with \(a = T[j] + i -1\) from the first three lines of \eqref{eq:fab_leq_d-2}.  In this case: 
        \begin{align*}
            L^C(-ap-bq) &= \O_C((T[m] - T[j])p + (T[j]-T[m] +1)q +x) \\ 
            &= \O_C(-n(p-q) + q +x).
        \end{align*}
        By assumption the Serre dual is effective, and since this bundle has degree $2 = g(C) - 1$, by Riemann--Roch, it is effective as well.
        The case \(T[\ell] = T[m] + 1\) is similar: by construction \(L^C\) satisfies the condition from line \(4\) or \(5\) of \eqref{eq:fab_leq_d-2}.  The only additional condition is
        from the first three lines of \eqref{eq:fab_leq_d-2} with \(a = T[j] + i -1\).  In this case: 
        \begin{align*}
            L^C(-ap-bq) &= \omega_C((T[m] - T[j])p + (T[j]-T[m] -1)q -x) \\ 
            &= \omega_C(n(p-q) - q -x),
        \end{align*}
        which is effective by assumption.
        \item[(6)] In this case, the only nontrivial conditions come from the first three lines of~\eqref{eq:fab_leq_d-2}, which exactly translate into the conditions on \(L^C\).  \qedhere
    \end{enumerate}
\end{proof}

Every tableau \(T \in \mathcal{T}^k(\lambda)\) falls into one of the cases~\eqref{it:llb_1}--\eqref{it:llb_6} of Lemma~\ref{lem:llb_g3}.  Lemma~\ref{lem:llb_g3}, therefore, produces a substack \(Z(i, T) \hookrightarrow  \W^\lambda(\mathcal{C}^{\smch})|_{\jmath^i(\H_{k, 3, 2})}\), whose fiber over \((C, p, q)\) is the line bundle \(L^C\).  

\begin{lem}\label{lem:coverdeg}
The cover \(Z(i, T) \to \jmath^i(\H_{k, 3, 2})\) is generically finite of degree \(1\) in case~\eqref{it:llb_1}, degree \(2\) in cases~\eqref{it:llb_2a}--\eqref{it:llb_2c}, degree \(3\) in case~\eqref{it:llb_3}, and degree \(6\) in case~\eqref{it:llb_6}, respectively.
\end{lem}
\begin{proof}
    In case~\eqref{it:llb_1}, the line bundle \(L^C\) is uniquely specified, and so \(Z(i, T) \to \jmath^i(\H_{k, 3, 2})\) is degree \(1\).

    In cases~\eqref{it:llb_2a}-\eqref{it:llb_2c} of Lemma~\ref{lem:llb_g3}, the line bundle \(L^C\) depends on the choice of a point \(z \in \{x,y\}\), where \(\O_C(x + y)\) is fixed.  If \(C\) is not hyperelliptic, then there are (at most) \(2\) choices for \(z\).  We therefore expect that generically there are exactly \(2\) distinct choices.  The calculations in Sections~\ref{sec:deltapq} and~\ref{sec:delta2p2q}  show that a general singular curve of genus \(3\) in the image of \(R_3 \to \overline{\H}_{k, 3, 2}\) satisfies this property.
Since this is an open condition, a general fiber will consist of two distinct points.

Let \(n \not\equiv 0, \pm 1, -2 \pmod{k}\).
    The line bundle \(L^C\) in case~\eqref{it:llb_3} of Lemma~\ref{lem:llb_g3}, depends on the choice of a point \(x \in C\) such that \(h^0(\omega_C(n(p-q) -q - x)) \geq 1\).  
    Since \(n \not\equiv 0 \pmod{k}\), and \(\O_C(p-q)\) has exact order \(k\) by assumption, the degree \(4\) line bundle \(\omega_C(n(p-q))\) has \(2\) global sections.
    As long as \(q\) is not a basepoint of the complete linear series of \(\omega_C(n(p-q))\), there exists a unique effective divisor \(D \in \Sym^3_C\) such that \(\omega_C(n(p-q) - q) \simeq \O_C(D)\).  Hence, when \(q\) is not a basepoint, the condition \(h^0(\omega_C(n(p-q) -q - x)) \geq 1\) is equivalent to the condition that \(x \in D\).  Generically, therefore, in case~\eqref{it:llb_3} of Lemma~\ref{lem:llb_g3}, there should be three distinct choices for \(x\) --- i.e., \(q\) is not a basepoint and \(D\) is reduced.  The calculations in Section~\ref{sec:deltan} show that a general singular curve of genus \(3\) in the image of \(R_3 \to \overline{\H}_{k, 3, 2}\) satisfies this property.  Since it is open, this implies that it holds generically.

In case~\eqref{it:llb_6} we have effective divisors 
\[(D_1, D_2, D_3) = (x_1 + y_1, x_2 + y_2, x_3 + y_3) \in (\Sym^2_C)^3\] such that
\begin{equation} \label{eq:dis} \O_C(D_1 - D_2) \cong \O_C(n(p - q)) \qquad \text{and} \qquad \O_C(D_1 - D_3) \cong \O_C(m(p - q)),
\end{equation}
We can give a nice geometric interpretation of the divisors $(D_1, D_2, D_3)$ by twisting up \eqref{eq:dis} by $\omega_C$. Since $\O_C(p - q)$ is 
exactly $k$-torsion, the line bundles
$\omega_C((n(p - q))$ and $\omega_C(m(p - q))$ define $g^1_4$'s on $C$, which are basepoint free for general \((C, p, q) \in \H_{k, 3, 2}\) by Lemma~\ref{lem:bpf} since this is an open condition. Since $\omega_C(-D_i)$ for $i = 2,3$ is effective, \eqref{eq:dis} twisted by $\omega_C$ implies that 
$D_1$ is contained in a fiber of both of these $g^1_4$'s. Hence, if we map $C \to \pp^1 \times \pp^1$ using these two $g^1_4$'s, the divisor $D_1$ is sent to a point. If $D_1$ consists of two distinct points, and the map $C \to \pp^1 \times \pp^1$ is birational onto its image, then this defines a node (or worse) of the image curve. The arithmetic genus of a curve of bidegree $(4,4)$ on $\pp^1 \times \pp^1$ is $9$, so in general, we expect to see $6$ nodes.  Since the condition for this $(4,4)$ model of the curve to have $6$ nodes is  open, to see that there are indeed $6$ nodes on a general curve, it suffices to exhibit a single curve for which this \((4,4)\) model has $6$ distinct nodes. The calculations in Section \ref{sec:eq_for_dmn} show that a general singular genus $3$ curve in the image of $R_3 \to \overline{\H}_{k,3,2}$ acquires $6$ simple nodes in its $(4,4)$ model.
\end{proof}

Now consider the closure \(\overline{Z}(i, T)\) of \(Z(i, T) \to \jmath^i(\H_{k, 3, 2})\) inside $W^\lambda(\mathcal{C}^{\smch})$. The fiber of $\overline{Z}(i,T)$ over \([X, p^0, p^g] \in \overline{\jmath}^i(\overline{\H}_{k, 3, 2}^{\smch}) \subset \overline{\H}_{k, g, 2}^{\smch}\), consists of \(\lambda\)-positive limit line bundles whose $t^{\mathrm{th}}$ aspect agrees with \(L_T^t\) for \(t \not\in \{i, i+1, i+2\}\).  By the classification of \(\lambda\)-positive limit line bundles from Section~\ref{sec:X}, any such limit line bundle is of the form \(L_{T'}\) for some \(T' \in \mathcal{T}^k(\lambda)\).  Hence \(T'\) must agree with \(T\) outside of \(\{i, i+1, i+2\}\).  The only possibilities for \(T'\) are listed above Lemma~\ref{lem:llb_g3} (depending on the case~\eqref{it:llb_1}--\eqref{it:llb_6}).  Since the number of possible \(T'\) in that list agrees with the generic degree of \(Z(i, T) \to \jmath^i(\H_{k, 3, 2})\) by Lemma~\ref{lem:coverdeg}, and \(W^\lambda(\C^{\smch}) \to \overline{\H}_{k, g, 2}^{\smch}\) is \'etale in a neighborhood of \(X\), the fiber of \(\overline{Z}(i, T)\) over \([X,p^0,p^g]\) must consist exactly of all tableaux \(T'\) that agree with \(T\) outside of \(\{i, i+1, i+2\}\).  We write 
\[\T^k(i, T) \colonequals \{T' \in \T^k(\lambda) : \forall j \not\in\{i, i+1, i+2\}, T'[j] = T[j] \}\]
for this set, so that
\begin{equation}\label{eq:fiber_ZiT}
    \overline{Z}(i,T)|_{[X, p^0, p^g]} = \T^k(i, T).
\end{equation}

Ranging over all \(T \in \T^k(\lambda)\), the distinct sets \(\T^k(i, T)\) give a disjoint union of \(\T^k(\lambda)\) and hence define an equivalence relation:
    \[T' \sim T \qquad \text{if and only if} \qquad \T^k(i,T') = \T^k(i, T).\]
Using this, we define
\[\mathcal{Z}_i \colonequals \bigcup_{T \in \mathcal{T}^k(\lambda)/\sim} Z(i, T) \subset \W^\lambda(\mathcal{C}^{\smch})|_{\jmath^i(\H_{k, 3, 2})}. \]
It follows from~\eqref{eq:fiber_ZiT} that \((\overline{\mathcal{Z}}_i)|_{[X, p^0, p^g]} = \T^k(\lambda)\).

\begin{remark}\label{rem:deg6_nm}
Let \(T\in \T^k(\lambda)\) fall into case~\eqref{it:llb_6} of Lemma~\ref{lem:llb_g3}.  Then \(n \colonequals T[i+1] - T[i]\) and \(m \colonequals T[i+2] - T[i]\) satisfy \(n, m, n-m \not\equiv 0, \pm 1 \pmod{k}\).  Since \(Z(i, T) = Z(i, \sC_{i+1} T)\), we may therefore assume that \(2 \leq n \leq m-2 \leq m \leq k-2\).
\end{remark}

\subsection{Definitions of covers over an open in $\H_{k,3,2}$} \label{sec:g3covers}

While the map 
\[Z(i,T)\hookrightarrow W^\lambda(\C^{\smch})|_{\jmath^i(\H_{k, 3, 2})}\]
depends on \(T\) and \(i\), many of these substacks agree as abstract covers of $\H_{k,3,2}$.

We can describe generically finite covers of \(\H_{k, 3, 2}\) corresponding to each case of Lemma~\ref{lem:llb_g3}.

\begin{enumerate}
\item [(2)] Let \(D \in \{2p, 2q, p+q\}\).  Then we define
\(V_{D}\) to be the generically degree \(2\) cover of \(\H_{k, 3, 2}\) parameterizing points \((x, y) \in C \times C\) such that \(\O_C(x + y) \simeq \omega_C(-D)\). (In \cite[Section 10.4]{larson.larson.vogt}, the cover \(V_{p+q}\) was denoted \(Y_S\)).  If \(T \in \T^k(\lambda)\) falls into cases~\eqref{it:llb_2a}--\eqref{it:llb_2c}, then \(Z(i, T)\) is generically isomorphic to the cover \(V_{p+q}\), or \(V_{2p}\), or \(V_{2q}\), respectively.

\item[(3)] 
Let \(n \not\equiv 0, \pm 1, -2 \pmod{k}\).  We define \(U_n\) to be the generically degree \(3\) cover of \(\H_{k, 3, 2}\) parameterizing tuples \((x, D) \in C \times \Sym^2_C\) such that \(\O_C(x + D) \simeq \omega_C(n(p-q) - q)\).
If \(T \in \T^k(\lambda)\) falls into case~\eqref{it:llb_3}, then   \(Z(i, T)\) is generically isomorphic to the cover \(U_n\).
 
\item[(6)] For integers \(n, m\) satisfying \(2 \leq n \leq m - 2 \leq m \leq k - 2\), define \(U_{m,n}\) to be the generically degree \(6\) cover of \(\H_{k, 3, 2}\) parameterizing tuples \((D_1, D_2, D_3) \in (\Sym^2_C)^3\) such that \(\O_C(D_1 - D_2) \simeq \O_C(n(p-q))\) and \(\O_C(D_1 - D_3) \simeq \O_C(m(p-q))\).  If \(T\) falls into case~\eqref{it:llb_6}, then  \( Z(i, T)\) is generically isomorphic to the cover \(U_{m,n}\).
\end{enumerate}

The following lemma plays a role analogous to Lemma \ref{lem:branchYn}.

\begin{lemma} \label{lem:non_containments}
Suppose $Z$ is any irreducible component of a multi-fold fiber product of the covers $V_{2p}, V_{2q}, U_n$ and $U_{m,n}$ dominating $\H_{k,3,2}$. Then $Z \times_{\H_{k,3,2}} V_{p+q}$ has a unique irreducible component dominating $\H_{k,3,2}$.
\end{lemma}

If \(k=3\), every \(T \in \T^{3}(\lambda)\) falls into case~\eqref{it:llb_1} or \eqref{it:llb_2a} of Lemma~\ref{lem:llb_g3}.  Hence, Lemma~\ref{lem:non_containments} is equivalent to the condition that \(V_{p+q}\) has a unique irreducible component dominating $\H_{k,3,2}$, which was shown in \cite[Section 10.4]{larson.larson.vogt}.

We first explain the conclusion of the argument assuming Lemma \ref{lem:non_containments}. Then we prove Lemma \ref{lem:non_containments} in the next section.

\subsection{Proof that $\mathsf{B}_i \in \m(\lambda)$, assuming Lemma \ref{lem:non_containments}}
Let us order $T_1, \ldots, T_N$ so that $\mathsf{B}_i T_j \neq T_j$ for $j \leq r$ and $\mathsf{B}_i T_j = T_j$ for $j \geq r+1$.
Recall that we write \(\overline{\H}_g \colonequals \overline{\H}_{k, g, 2}^{\smch}\).
It suffices to show that $(T_1, \ldots, T_N)$ and $(\mathsf{B}_i T_1, \ldots, \mathsf{B}_i T_N) = (\mathsf{B}_i T_1, \ldots, \mathsf{B}_i T_r, T_{r+1}, \ldots, T_N)$ are in the same irreducible component (which necessarily dominates $\bar{\jmath}^i(\overline{\H}_3)$, since \(\overline{Z}(i, T_j)\) is \'etale in a neighborhood of \([X, p^0, p^g]\)) of
\[\overline{\mathcal{Z}}_i \times_{\bar{\jmath}^i(\overline{\H}_3)} \cdots \times_{\bar{\jmath}^i(\overline{\H}_3)} \overline{\mathcal{Z}}_i = \bigcup_{(A_1, \ldots, A_N) \in (\mathcal{T}^k(\lambda)/\sim)^N} \overline{Z}(i, A_1) \times_{\bar{\jmath}^i(\overline{\H}_3)} \cdots \times_{\bar{\jmath}^i(\overline{\H}_3)} \overline{Z}(i, A_N).\]

Note that \((T_1, \dots, T_N)\) lies in the term
\begin{align} \overline{Z}(i, T_1) \times_{\bar{\jmath}^i(\overline{\H}_3)} \cdots \times_{\bar{\jmath}^i(\overline{\H}_3)} \overline{Z}(i, T_N) = \prod_{j=1}^r \overline{Z}(i,T_j) \times_{\bar{\jmath}^i(\overline{\H}_3)} \prod_{j > r} \overline{Z}(i, T_j). \label{eq:Zprod}
\end{align}

We have that \((T_1, \dots, T_r)\) is a point of the first term  $\prod_{j=1}^r \overline{Z}(i, T_j)$ above.
By \cite[Section 10.4]{larson.larson.vogt}, for $j \leq r$, the  cover \(\overline{Z}(i, T_j) \to \bar{\jmath}^i(\overline{\H}_3)\) has a unique irreducible component dominating the base, and
the cover involution sends \(T_j \mapsto \mathsf{B}_{i}T_j\).
By Lemma \ref{lem:cover_inv}, the \(r\)-fold self fiber product \(\prod_{j=1}^r \overline{Z}(i, T_j)\) has \(2^{r-1}\) components dominating \(\bar{\jmath}^i(\overline{\H}_3)\), each generically isomorphic to \(\overline{Z}(i, T_j) \to \overline{\H}_3\). 
Again, since \(\overline{Z}(i, T_j)\) is \'etale in a neighborhood of \([X, p^0, p^g]\), there is a unique component of \(\prod_{j=1}^r \overline{Z}(i, T_j)\) dominating \(\bar{\jmath}^i(\overline{\H}_3)\) and whose fiber over \([X, p^0, p^g]\) is precisely  \((T_1, \dots, T_r)\) and \((\mathsf{B}_i T_1, \dots, \mathsf{B}_i T_r)\).  We call this component \(\overline{Z}^\circ\).

Meanwhile, let $\overline{Z}'$ be the unique irreducible component of
$\prod_{j > r} \overline{Z}(i, T_j)\) that contains $(T_{r+1},\ldots, T_N)$ (and dominates \(\bar{\jmath}^i(\overline{\H}_3)\)). By Lemma~\ref{lem:non_containments}, we know that $\overline{Z}^\circ \times_{\bar{\jmath}^i(\overline{\H}_3)} \overline{Z}'$ has a unique irreducible component dominating \(\bar{\jmath}^i(\overline{\H}_3)\). The points
$(T_1, \ldots, T_r, T_{r+1}, \ldots, T_N)$ and $(\mathsf{B}_i T_1, \ldots, \mathsf{B}_i T_r,T_{r+1}, \ldots, T_N)$ are necessarily contained in a component dominating the base. Since there is a unique irreducible component dominating the base, $(T_1, \ldots, T_r, T_{r+1}, \ldots, T_N)$ and $(\mathsf{B}_i T_1, \ldots, \mathsf{B}_i T_r,T_{r+1}, \ldots, T_N)$ must lie in the same irreducible component of $\overline{Z}^\circ \times_{\overline{\jmath}^i(\overline{\H}_3)} \overline{Z}'$
and hence in the same component of $\overline{\mathcal{Z}}_i \times_{\overline{\jmath}^i(\overline{\H}_3)} \cdots \times_{\overline{\jmath}^i(\overline{\H}_3)} \overline{\mathcal{Z}}_i$.

\subsection{Proof of Lemma \ref{lem:non_containments}} \label{sec:45proof}
Each of the covers in Section 
\ref{sec:g3covers} extends naturally over $\overline{\H}_{k,3,2}^{\ch}$ by taking the closure of an appropriate locus inside a product of symmetric powers of the universal curve. We denote this closure by the same letter with a bar over it (i.e., \(\overline{V}_{D}, \overline{U}_{n},\) and \(\overline{U}_{m, n}\)).  To prove Lemma~\ref{lem:non_containments}, it suffices to prove the analogous statement for these closures; that is, the fiber product of \(\overline{V}_{p+q}\) and any irreducible component $Z$ of a multi-fold fiber product of \(\overline{V}_{2p}, \overline{V}_{2q}, \overline{U}_{n},\) and \(\overline{U}_{m,n}\) that dominates \(\overline{\H}_{k,3,2}^{\ch}\) has a unique irreducible component dominating \(\overline{\H}_{k,3,2}^{\ch}\).

To establish this, we study these closures pulled back to an open subscheme $\R_3 \subset \Sym^3 \pp^1$, which we now define.
 Let $\zeta$ be a primitive $k$th root of unity.
We define $\R_3 \subset \Sym^3 \pp^1$ as the open subset of unordered triples $(r_1, r_2, r_3) \in \pp^1$ such that 
\begin{itemize}
    \item $r_i \neq r_j$ for all $i \neq j$
    \item $r_i \neq \zeta r_j$ for every $i, j$ (possibly equal)
     \item $r_i \neq 0, \infty$ for all $i$.
\end{itemize}

Notice that the requirement $r_i \neq \infty$ means that $\{r_1, r_2, r_3\}$ can be represented as the roots of a monic polynomial $x^3 - e_1 x^2 + e_2 x  - e_3$. Here, the $e_i$ correspond to elementary symmetric polynomials in the $r_i$ and give us coordinates on $R_3 \subset \mathbb{A}^3 \subset \pp^3 = \Sym^3 \pp^1$.
There is a natural map $R_3 \to \overline{\H}_{k,3,2}^{\ch}$ defined by gluing $r_i$ to $\zeta r_i$ for $i = 1, 2, 3$. Indeed, gluing these points defines an arithmetic genus $3$ curve $C$ whose normalization is $\pp^1$. Moreover, the points glued lie in the same fiber of the degree $k$ map $\pp^1 \to \pp^1$ totally ramified at $0$ and $\infty$, so taking $p = 0$ and $q  = \infty$, we see that $(C, p, q)$ defines a point of $\overline{\H}_{k,3,2}^{\ch}$.

In order to prove results about the irreducibility of fiber products of our covers via pullback to $R_3$, we need the following lemma. 

\begin{lem} \label{lem:flatness}
Each of the covers $\overline{V}_{p+q}, \overline{V}_{2p}, \overline{V}_{2q}, \overline{U}_n, \overline{U}_{m,n}$ is finite flat over an open substack of $\overline{\H}_{k,3,2}^{\ch}$, which contains an open subscheme of $R_3$. 
\end{lem}
\begin{proof}
The case $\overline{V}_{p+q}$ was already established in \cite[Proposition 10.6]{larson.larson.vogt}. The argument for $\overline{V}_{2p}, \overline{V}_{2q}$ are very similar.
Indeed, let $\pi \colon \mathcal{C} \to \overline{\H}^{\ch}_{k,3,2}$ be the universal curve
with universal sections $\fp$ and $\fq$.
Consider the line bundle $\omega_{\mathcal{C}/\overline{\H}^{\ch}_{k,3,2}}(-2\fp)$ on $\mathcal{C}$. 
Define \(A_{2p} \subset \overline{\H}^{\ch}_{k, 3, 2}\) to be the open over which \(C\) is irreducible and the restriction \(\omega_C(-2p)\) has a unique global section.  By Remark~\ref{rem:2p2q}, \(A_2\) contains \(R_3\) (and in particular is dense).
By cohomology and base change, \(\pi_* \omega_{\mathcal{C}/\overline{\H}^{\ch}_{k,3,2}}(-2\fp)|_{A_{2p}}\) is a line bundle, we denote \(\mathscr{L}\).  Also by cohomology and base change, the evaluation map
\[\pi^* \mathscr{L} \to \omega_{\mathcal{C}/\overline{\H}^{\ch}_{k,3,2}}(-2\fp)|_{\C|_{A_{2p}}}\]
 of line bundles on \(\C|_{A_{2p}}\) vanishes precisely along the relative Cartier divisor \(\overline{V}_{2p}|_{A_{2p}} \subset \C|_{A_{2p}}\).
The argument for $\overline{V}_{2q}$ is identical with $\fp$ replaced by $\fq$.

The \(\overline{U}_n\) case is similar.  Consider the line bundle $\omega_{\mathcal{C}/\overline{\H}^{\ch}_{k,3,2}}(n(\fp-\fq) - \fq)$ on \(\C\).  Let \(A_n \subset \overline{\H}_{k, 3, 2}^{\ch}\) be the open where $C$ is irreducible and the restriction \(\omega_C(n(p-q)-q)\) to the fiber over \((C, p, q)\in A_n\) has a unique section whose vanishing is supported on \(C^{\mathrm{sm}}\). By Lemma~\ref{lem:bpf} and Remark~\ref{rem:un}, \(A_n\) contains \(R_3\) (and in particular is dense).  Again, cohomology and basechange proves that \(\pi_*\omega_{\mathcal{C}/\overline{\H}^{\ch}_{k,3,2}}(n(\fp-\fq) - \fq)|_{A_n}\) is a line bundle and that the vanishing of the map
\[\pi^* \pi_*\omega_{\mathcal{C}/\overline{\H}^{\ch}_{k,3,2}}(n(\fp-\fq) - \fq)|_{A_n} \to \omega_{\mathcal{C}/\overline{\H}^{\ch}_{k,3,2}}(n(\fp-\fq) - \fq)|_{\C|_{A_n}}\]
of line bundles on \(\C|_{A_n}\) defines the relative Cartier divisor \(\overline{U}_n|_{A_n} \subset \C|_{A_n}\).

For $\overline{U}_{m,n}$, consider the relative Hilbert scheme $\Hilb^2 \C \to \overline{\H}_{k,3,2}^{\ch}$ of length $2$ subschemes in the fibers of $\C \to \overline{\H}_{k,3,2}^{\ch}$. This time, we show that $\overline{U}_{m,n}$ is cut out by an intersection of two relative Cartier divisors inside $\Hilb^2 \C$ over an appropriate open in \(\overline{\H}_{k, 3, 2}^{\ch}\) containing a dense open in \(R_3\).
Let $\pi' \colon \C' \colonequals \Hilb^2 \C \times_{\overline{\H}^{\ch}_{k,3,2}} \C \to \Hilb^2 \C$ be the pullback of the universal curve to $\Hilb^2 \C$ and let $\D \subset \C'$ be the universal relative degree $2$ subscheme. 
Write $\fp'$ and $\fq'$ for the pullbacks of the universal sections.
On $\C'$ consider the line bundle $\omega_{\C'/\Hilb^2 \C}(n(\fp' - \fq'))$ and the restriction map
\[\omega_{\C'/\Hilb^2 \C}(n(\fp' - \fq')) \to \omega_{\C'/\Hilb^2 \C}(n(\fp' - \fq'))|_{\D}\]
Since $n \not\equiv 0 \pmod k$, the restriction of $\omega_{\C'/\Hilb^2 \C}(n(\fp' - \fq'))$ to every fiber is a degree $4$ line bundle that is not isomorphic to the canonical. Hence, its restriction to every irreducible fiber has two global sections. Let $\overline{\H}_{k,3,2}^{\chirr} \subset \overline{\H}_{k,3,2}^{\ch}$ be the open locus over which $C$ is irreducible.
Pushing forward by $\pi'$ and applying the theorem on cohomology and base change, we obtain a map of rank $2$ vector bundles on $\Hilb^2 \C|_{\overline{\H}_{k,3,2}^{\chirr}}$:
\begin{equation}\label{eq:rank2}\pi'_* \omega_{\C'/\Hilb^2 \C}(n(\fp' - \fq')) \to \pi'_*\omega_{\C'/\Hilb^2 \C}(n(\fp' - \fq'))|_{\D}.
\end{equation}
Furthermore, this map of vector bundles has a nonzero kernel in the fiber over $(C, p, q, D) \in \Hilb^2 \C|_{\overline{\H}_{k,3,2}^{\chirr}}$ 
precisely when one of the sections of $\omega_C(n(p - q))$ vanishes at $D$. Thus, the locus of $(C, p, q, D) \in \Hilb^2 \C$ such that $D$ is contained in a fiber of the $g^1_4$ given by $\omega_C(n(p - q))$ is a Cartier divisor, cut out by the vanishing of the determinant of \eqref{eq:rank2}. Similarly, replacing $n$ with $m$, the locus of 
$(C, p, q, D) \in \Hilb^2 \C$ such that $D$ is contained in a fiber of the $g^1_4$ given by $\omega_C(m(p - q))$ is also a Cartier divisor. Let $A_{m,n} \subset \overline{\H}_{k,3,2}^{\chirr}$ be the open locus over which the intersection of these two Cartier divisors inside $\Hilb^2 \C$ maps finitely to the base and $D$ is supported in $C^{\mathrm{sm}}$. By Remark \ref{rem:umn}, we have that $A_{m,n}$ contains a non-empty open subset of $R_3$ (and hence is dense). The restriction $\overline{U}_{m,n}|_{A_{m,n}}$ is a complete intersection inside the smooth locus of $\Hilb^2\C$, which is a finite cover of $A_{m,n}$ and hence flat by miracle flatness.
\end{proof}

To establish that $\overline{V}_{p+q} \times_{\overline{\H}_{k,3,2}^{\ch}} Z$ has a unique irreducible component dominating $\overline{\H}_{k,3,2}^{\ch}$, we claim it suffices to show that for any irreducible component $Z'$ of the restriction of $Z$ to $R_3$,
the fiber product $\overline{V}_{p+q}|_{R_3} \times_{R_3} Z'$ has a unique component dominating $R_3$. Indeed, \(Z' \to R_3\) is generically \'etale by the nonvanishing of the discriminants computed in the following subsections.  If $\overline{V}_{p+q} \times_{\overline{\H}_{k,3,2}^{\ch}} Z$ had more than one dominating component, each would generically be a section over $Z$, and so for every $Z' \subset Z|_{R_3}$, the fiber product $\overline{V}_{p+q}|_{R_3} \times_{R_3} Z'$
would also have more than one dominating component.

 The uniqueness of an irreducible component of these fiber products dominating $R_3$ depends only on the function fields of \(\overline{V}_{D}|_{R_3}\), \(\overline{U}_{n}|_{R_3}\), and \(\overline{U}_{m, n}|_{R_3}\).  We may therefore work with any birational models \(\mathcal{V}_D \to R_3\), \(\mathcal{U}_n \to R_3\) and \(\mathcal{U}_{m, n} \to R_3\) for these function field extensions.

We will define finite covers \(\mathcal{V}_D \to R_3\), \(\mathcal{U}_n \to R_3\) and \(\mathcal{U}_{m,n} \to R_3\) of degrees \(2\), \(3\), and \(6\) respectively, and we will write
\[\Delta_{D} = \mathrm{Br}(\mathcal{V}_{D}), \qquad \Delta_{n} = \mathrm{Br}(\mathcal{U}_{n}), \qquad \Delta_{m,n} = \mathrm{Br}(\mathcal{U}_{m,n}),
\]
for their branch divisors.
The branch divisor of any component of the multi-fold fiber product of $\mathcal{V}_{2p}, \mathcal{V}_{2q}, \mathcal{U}_{n}, \mathcal{U}_{m,n}$ is contained in the union of branch divisors of $\mathcal{V}_{2p}, \mathcal{V}_{2q}, \mathcal{U}_{n}, \mathcal{U}_{m,n}$.

Hence, to prove Lemma \ref{lem:non_containments}, it suffices by Lemma~\ref{lem:fiberdouble} to show that $\Delta_{p+q}$ has a reduced component which is not contained in the union of all $\Delta_{2p}, \Delta_{2q}, \Delta_{n}, \Delta_{m,n}$. Indeed, this will show that the fiber product of $\mathcal{V}_{p+q}$ with any irreducible component of a multi-fold fiber product of the $\mathcal{V}_{2p}, \mathcal{V}_{2q}, \mathcal{U}_n, \mathcal{U}_{m,n}$ is irreducible.

\subsubsection{Equation for \(\Delta_{p+q}\)} \label{sec:deltapq}
The double cover $\mathcal{V}_{p+q} \to R_3$ was  studied in
\cite[Section 10.4]{larson.larson.vogt}, which we now recall.  These computations can be found in our \href{https://github.com/ivogt161/construction_monodromy}{GitHub Repository}.  The fiber of $\overline{V}_{p+q}|_{R_3}$ over a general point $(C, p, q) \in \R_3$ is the points \((x, y)\in C^2\) such that \(\O_C(x + y) \simeq \omega_C(-p - q)\). 
We define the cover $\mathcal{V}_{p+q} \to R_3$ to be the points $(x, y) \in (\pp^1)^2$ defined by the condition that
a meromorphic \(1\)-form on the normalization \(\pp^1\) vanishing at $p, q, x, y$ descends to the nodal curve. This gives rise to two equations, which we view as linear equations in $y$ whose coefficients are linear in $x$. 
These two linear equations in $y$ have a common solution when their coefficients are proportional, which yields a degree $2$ equation in $x$. After dividing through by a term which is a unit on $R_3$, we find that $\mathcal{V}_{p+q} \to R_3$ is the double cover given by the equation
\begin{equation}\label{eq:deltapq}
    (\zeta + 1)e_2 \cdot x^2 - [\zeta e_1e_2 + (\zeta^2 + \zeta + 1)e_3]\cdot x + (\zeta^2 + \zeta)e_1e_3 = 0,
\end{equation}
where \(e_1, e_2, e_3\) are the elementary symmetric functions of \(r_1, r_2, r_3\).

\begin{remark}
    As argued in Proposition 10.6 and the paragraph following its proof in \cite{larson.larson.vogt}, \eqref{eq:deltapq} is actually the equation for \(\overline{V}_{p+q}|_{R_3} \to R_3\) over the complement of the locus given by $r_i^2 = r_j^2$, which, on $R_3$, is defined by the vanishing of the symmetric equation 
    \((r_1+r_2)(r_2 + r_3)(r_3+r_1) = e_1e_2 - e_3\). This is exactly the locus where one of the roots of \eqref{eq:deltapq} is supported at a point in $\pp^1$ lying over a node of $C$.
\end{remark}

The branch divisor of the double cover \eqref{eq:deltapq} is defined by the discriminant
\begin{align*}
\delta_{p+q} &= (\zeta e_1e_2 + (\zeta^2 + \zeta + 1)e_3)^2 - 4(\zeta + 1)(\zeta^2 + \zeta)e_1e_2e_3\\
& = \zeta^2 (e_1e_2)^2 - [2\zeta(\zeta^2 + 3\zeta + 1)](e_1e_2)e_3 + (\zeta^2 + \zeta + 1)^2e_3^2 \\
& = (\zeta e_1e_2 - (\zeta^2 + 3\zeta + 1 + 2(\zeta + 1)\xi) e_3)(\zeta e_1e_2 - (\zeta^2 + 3\zeta + 1 - 2(\zeta + 1)\xi) e_3),
\end{align*}
where $\xi^2 = \zeta$.
Because the above equation factors, we see that 
\[\Delta_{p+q} = V(\delta_{p+q}) = \Delta_{p+q}^1 \cup \Delta_{p+q}^2,\] where each of $\Delta_{p+q}^i$ is reduced and irreducible when \(k \geq 4\), since the \(e_3\) coefficients in the third line above multiply to \((\zeta^2 + \zeta + 1)^2 \neq 0\).  If \(k=3\), taking $\xi$ to be the sixth root of unity $-\zeta^2$, we have that \(\Delta^1_{p+q}\) is reduced and irreducible, while \(\Delta^2_{p+q} = V(e_1e_2)\) is reduced but reducible.  When \(k=3\), this therefore establishes that the branch divisor of \(V_{p+q} \to \H_{k,3,2}\) has a reduced component, which proves Lemma~\ref{lem:non_containments} in this case.  For the rest of this section, we assume that \(k\geq 4\).

Taking the closure of \(\Delta_{p+q}^1\) inside $\Sym^3 \pp^1$, we note for future reference that
\begin{equation} \label{eq:ourpts} (e_1, e_2, e_3) = (0, 1, 0), (\zeta^2 + 3\zeta + 1 + 2(\zeta + 1)\xi, \zeta, \zeta^2) \in \overline{\Delta^1_{p+q}} \subset \Sym^3 \pp^1.
\end{equation}

Since $\Delta^1_{p+q}$ is irreducible, if it were contained in the union of $\Delta_{2p}, \Delta_{2q}, \Delta_{m,n}, \Delta_n$ it would have to be contained in one of them.
Thus, to prove Lemma \ref{lem:non_containments}, it now suffices to show that $\Delta^1_{p+q}$ is not contained in any of $\Delta_{2p}, \Delta_{2q}, \Delta_{m,n}, \Delta_n$. To show that these divisors do not contain $\Delta^1_{p+q}$, we show that their closures in $\Sym^3 \pp^1$ do not contain one of the points in \eqref{eq:ourpts}.

\subsubsection{Equations for $\Delta_{2p}$ and $\Delta_{2q}$}\label{sec:delta2p2q}
These two cases are similar to the calculation of $\Delta_{p+q}$. The fiber of $\overline{V}_{2p}|_{\R_3} \to \R_3$ over a general \((C, p, q) \in R_3\) is given by the points \((x, y) \in C^2\) such that \(\O_C(x + y) \simeq \omega_C(-2p)\).  Similarly for  $\overline{V}_{2q}|_{\R_3} \to \R_3$, except \(\O_C(x + y) \simeq \omega_C(-2q)\).  In other words, there is a meromorphic \(1\)-form on the normalization \(\pp^1\) with a simple zero at \(x\), and at \(y\), and a double zero at either \(0\) or \(\infty\).  In order to descend to a section of the dualizing sheaf of the three-nodal curve, the residues at \(r_1\) and at \(r_1\zeta\) and the residues at \(r_2\) and at \(r_2\zeta\) must sum to \(0\). Because the sum of all residues is zero, this will imply that the sum of the residues at $r_3$ and $r_3 \zeta$  is zero.

In the first case (double root at \(0\), case \eqref{it:llb_2b} in Lemma~\ref{lem:llb_g3}), this gives two equations:
{\scriptsize
\[\frac{r_1^2(r_1-x)(r_1-y)}{(r_1-r_1\zeta)(r_1-r_2)(r_1-r_2\zeta)(r_1-r_3)(r_1-r_3\zeta)} + \frac{(r_1\zeta)^2(r_1\zeta-x)(r_1\zeta-y)}{(r_1\zeta-r_1)(r_1\zeta-r_2)(r_1\zeta-r_2\zeta)(r_1\zeta-r_3)(r_1\zeta-r_3\zeta)} = 0.\]
\[\frac{r_2^2(r_2-x)(r_2-y)}{(r_2-r_2\zeta)(r_2-r_1)(r_2-r_1\zeta)(r_2-r_3)(r_2-r_3\zeta)} + \frac{(r_2\zeta)^2(r_2\zeta-x)(r_2\zeta-y)}{(r_2\zeta-r_2)(r_2\zeta-r_1)(r_2\zeta-r_1\zeta)(r_2\zeta-r_3)(r_2\zeta-r_3\zeta)} = 0.\]
}
Clearing denominators, we obtain two equations which are linear in $y$ with coefficients that are linear in $x$. We define $\mathcal{V}_{2p}$ to be the subscheme of $R_3 \times (\pp^1)^2$ defined by these two equations.
Eliminating $y$, and dividing through by 
extraneous factors which are all units on \(R_3\), we obtain the quadratic equation in $x$ defining the cover:
\begin{equation}\label{eq:2p}
    e_1\cdot x^2 - (\zeta + 1)e_2 \cdot x + (\zeta^2 + \zeta + 1)e_3 = 0.
\end{equation}
The defining equation of $\Delta_{2p}$ is the discriminant of the above quadratic equation.
Note that when $(e_1, e_2, e_3) = (0, 1, 0)$, the above quadratic equation does not have a double root, so $\Delta^1_{p+q}$ is not contained in $\Delta_{2p}$.

In the second case (double root at \(\infty\), case \eqref{it:llb_2c} in Lemma~\ref{lem:llb_g3}), this gives two equations:
{\scriptsize
\[\frac{(r_1-x)(r_1-y)}{(r_1-r_1\zeta)(r_1-r_2)(r_1-r_2\zeta)(r_1-r_3)(r_1-r_3\zeta)} + \frac{(r_1\zeta-x)(r_1\zeta-y)}{(r_1\zeta-r_1)(r_1\zeta-r_2)(r_1\zeta-r_2\zeta)(r_1\zeta-r_3)(r_1\zeta-r_3\zeta)} = 0.\]
\[\frac{(r_2-x)(r_2-y)}{(r_2-r_2\zeta)(r_2-r_1)(r_2-r_1\zeta)(r_2-r_3)(r_2-r_3\zeta)} + \frac{(r_2\zeta-x)(r_2\zeta-y)}{(r_2\zeta-r_2)(r_2\zeta-r_1)(r_2\zeta-r_1\zeta)(r_2\zeta-r_3)(r_2\zeta-r_3\zeta)} = 0.\]
}
Clearing denominators,
we again obtain two equations which are linear in $y$, with coefficients that are linear in $x$. We define $\mathcal{V}_{2q}$ to be the subscheme of $R_3 \times (\pp^1)^2$ defined by these two equations.
Eliminating $y$, and dividing through by 
extraneous factors which are all units on \(R_3\), we obtain the quadratic equation in $x$ defining the cover:
\begin{equation}\label{eq:2q}
    (\zeta^2 + \zeta + 1) \cdot x^2 - (\zeta^2 + \zeta) e_1 \cdot x +  \zeta^2e_2 = 0.
\end{equation}
Again, note that when $(e_1, e_2, e_3) = (0, 1, 0)$, since \(k \geq 4\), the above quadratic equation does not have a double root, so $\Delta^1_{p+q}$ is not contained in $\Delta_{2q}$.

\begin{remark} \label{rem:2p2q}
    In these cases, we check in the code that the roots of~\eqref{eq:2p} and \eqref{eq:2q} can never be supported at a point of \(\pp^1\) lying over a node of \(C\) for any \((C, p, q) \in R_3\).  Therefore \eqref{eq:2p} and \eqref{eq:2q} actually define the covers \(\overline{V}_{2p}|_{R_3} \to R_3\) and \(\overline{V}_{2q}|_{R_3} \to R_3\). In particular, for any $(C, p, q) \in R_3$, we have $\omega_C(-2p)$ and $\omega_C(-2q)$ have a unique section, whose vanishing is supported away from the nodes.
\end{remark}

\subsubsection{Equation for $\Delta_n$}\label{sec:deltan}
These computations can be found in our \href{https://github.com/ivogt161/construction_monodromy}{GitHub Repository}.
Over a general point $(C, p, q) \in R_3$, the fiber of $\overline{U}_n|_{\R_3} \to \R_3$ is determined by a pair \((x, D) \in C \times \Sym^2_C\) such that \(\O_C(x + D + q) \simeq \omega_C(n(p-q))\).  In other words, there is a meromorphic \(1\)-form on the normalization \(\pp^1\) with simple poles allowed at the preimages of the nodes \(r_i\) and \(r_i\zeta\), and a zero of order \(n+1\) at \(\infty\), simple zeros along \(x + D\), and a pole at \(p\) of order \(n\).  Let \(t^2 - at + b\) be the degree \(2\) equation specifying \(D\) on the normalization \(\pp^1\).  The unique such meromorphic \(1\)-form on \(\pp^1\) is (up to scale)
\[\alpha \colonequals \frac{(t-x)(t^2 - at + b) dt}{t^n(t-r_1)(t-r_1\zeta)(t-r_2)(t-r_2\zeta)(t-r_3)(t-r_3\zeta)}.\]
In order to descend to the three-nodal curve, the residues at \(r_i\) and \(r_i \zeta\) must sum to \(0\).  This gives rise to three conditions, for each choice of \(i \in \{1, 2, 3\}\) (where \(\{j, \ell\} = \{1, 2, 3\} \smallsetminus \{i\}\)):
{\scriptsize
\[\frac{(r_i-x)(r_i^2 - ar_i + b)}{r_i^n(r_i -r_i\zeta)(r_i-r_j)(r_i -  r_j\zeta)(r_i - r_\ell)(r_i -  r_\ell\zeta)} + \frac{(r_i\zeta-x)(r_i^2\zeta^2 - ar_i\zeta + b)}{r_i^n\zeta^n(r_i\zeta -r_i)(r_i\zeta-r_j)(r_i\zeta -  r_j\zeta)(r_i\zeta - r_\ell)(r_i\zeta -  r_\ell\zeta)} =0.\]}
Canceling common factors (which are units on $R_3$) and cross-multiplying yields three equations:
\[\zeta^{n+2} (r_i -x)(r_i^2 - ar_i + b)(r_i\zeta-r_j)(r_i\zeta - r_\ell) - (r_i\zeta-x)(r_i^2\zeta^2 - ar_i\zeta + b)(r_i-r_j\zeta)(r_i - r_\ell\zeta) = 0.\]
We define $\mathcal{U}_n \to R_3$ to be the subscheme of $R_3 \times \pp^1 \times \Sym^2 \pp^1$ defined by these equations.
These equations are linear in \(a\) and \(b\). We write this as a system of three linear equations in $b$ whose coefficients are constant or linear in $a$. There is a common solution for $b$ when the $2 \times 2$ minors of this linear system vanish. These three $2 \times 2$ minors give rise to three linear equations in $a$, whose coefficients are quadratic in $x$. The $2 \times 2$ minors of this linear system in turn yield three degree $4$ polynomials in $x$. These degree $4$ polynomials each factor as a unit on $R_3$ times a linear form $c_ix + d_i$ (for $i = 1,2,3$) times a common cubic equation
\begin{equation} \label{cubic}
    (\zeta^{n+2} - 1) \cdot x^3 -  (\zeta^{n+2} - \zeta)e_1  \cdot x^2 + (\zeta^{n+2} - \zeta^2)e_2  \cdot x -  (\zeta^{n+2} - \zeta^3)e_3 =0.
\end{equation}

To establish that this degree $3$ equation defines $\mathcal{U}_n \to R_3$, we check that the linear terms $c_ix + d_i$ for $i = 1,2,3$ have no common zeros. 
To do this, we compute the three $2 \times 2$ minors of the matrix $\left(\begin{matrix} c_1 & d_1 \\ c_2 & d_2  \\ c_3 & d_3\end{matrix}\right)$ and find that each factors as a unit on $R_3$ times a homogeneous quadratic polynomial in $r_1, r_2, r_3$. The three different homogeneous quadratic equations 
take the form $q(r_1, r_2, r_3), q(r_1, r_3, r_2)$ and $q(r_2,r_3,r_1)$ where 
\begin{align*} q(X, Y, Z) &= (\zeta^{n+2} - 1) (\zeta^{n+3} - 1)XY - \zeta (\zeta^n - 1)(\zeta^{n+3} - 1)XZ \\
& \qquad -\zeta (\zeta^n - 1) (\zeta^{n+3} - 1)YZ + \zeta^2(\zeta^n - 1)(\zeta^{n+1} - 1)Z^2.
\end{align*}
Since \(Z\) is the only variable whose square appears as a monomial in \(q(X, Y, Z)\), and the two permutations \((r_1, r_3, r_2)\) and \((r_2, r_3, r_1)\) of \((r_1, r_2, r_3)\) do not fix the last coordinate,
the three quadratic polynomials $q(r_1, r_2, r_3), q(r_1, r_3, r_2)$ and $q(r_2,r_3,r_1)$ are distinct.

If $n = -3$, then $q(X,Y,Z)$ is a nonzero multiple of $Z^2$, so the three quadratic equations are unit multiples of $r_1^2, r_2^2, r_3^2$ and hence are all units on $R_3$. 
Suppose for the remainder that $n \neq -3$.
We compute that the discriminant of $q$ is
\[(-1/4) \zeta^{n+2} (\zeta^n - 1) (\zeta + 1) (\zeta - 1)^2  (\zeta^{n+2} - 1)  (\zeta^{n+3} - 1)^2\]
which is nonvanishing, since $n \neq 0, -2, -3$.
Hence, each of the quadratic equations are irreducible. Because they are distinct, their common vanishing in $\pp^2$ with coordinates $[r_1:r_2:r_3]$ has at most $4$ points. 

As checked in the \href{https://github.com/ivogt161/construction_monodromy}{GitHub Repository}, permuting $r_1, r_2, r_3$ has the effect of permuting the rows of $\left(\begin{matrix} c_1 & d_1 \\ c_2 & d_2  \\ c_3 & d_3\end{matrix}\right)$.
Hence, if $[r_1:r_2:r_3]$ is in the vanishing locus of $q(r_1, r_2, r_3)$, $q(r_1,r_3,r_2)$, $q(r_2,r_3,r_1)$, then $[r_{\sigma(1)}: r_{\sigma(2)}:r_{\sigma(3)}]$ is also in the  vanishing locus for all $\sigma \in S_3$. It follows that
$[r_1:r_2:r_3]$ must have a non-trivial stabilizer under the $S_3$ action.

\medskip
\textit{Case 1: the stabilizer contains a transposition.}
If two of the coordinates are equal, 
then the point lies outside of \(R_3\).
Otherwise,
if no two of the coordinates are equal and the stabilizer of $[r_1:r_2:r_3]$ contains a transposition, then one coordinate must be \(0\) and the other two negatives of each other.  This also lies outside of \(R_3\). 

\medskip
\textit{Case 2: the stabilizer contains a $3$-cycle.} 
Suppose without loss of generality that $(123) \in S_3$ is in the stabilizer of $[r_1:r_2:r_3]$. Then, $r_1 = \lambda r_2, r_2 = \lambda r_3$ and $r_3 = \lambda r_1$. Combining these equations, we see that $\lambda^3 = 1$. If $\lambda = 1$, then the stabilizer also contains a transposition and so is dealt with by the first case above. Otherwise $\lambda = \omega$ is a primitive cube root of unity and $[r_1:r_2:r_3] = [1: \omega: \omega^2]$. In this case, one checks directly that 
\begin{equation}
    q(1, \omega, \omega^2) = \omega(\zeta -\omega) (\zeta -\omega^2)  (\zeta^{n+1} - 1)(\zeta^{n+2} - 1) \neq 0.
\end{equation}

\medskip

Hence, the linear terms \(c_i x + d_i\) for \(i = 1, 2, 3\) have no common zeros on \(R_3\).  Thus the cubic in \eqref{cubic} defines the cover \(\mathcal{U}_n \to R_3\).
The defining equation of $\Delta_{n}$ is the discriminant of the cubic polynomial in \eqref{cubic}. (Recall that $n \neq -2$ by Remark~\ref{rem:case3_n}, so the first coefficient of \eqref{cubic} is nonvanishing). 
Substituting $(e_1, e_2, e_3) = (0, 1, 0)$ into this discriminant yields,
\begin{equation}
    -4\zeta^6 (\zeta^n - 1)^3   (\zeta^{n+2}- 1),
\end{equation}
which is nonvanishing since $n \neq 0, -2$. Hence, $\Delta_{p+q}^1$ is not contained in $\Delta_n$ for any $n$.

\begin{remark} \label{rem:un}
We check in the code that the roots of \eqref{cubic} are never supported over the preimage of a node. In particular, for any $(C, p, q) \in R_3$, we see that $\omega_C(n(p-q) - q)$ has a unique section whose vanishing is supported away from the nodes. Moreover, it follows that
\(\mathcal{U}_n \to R_3\) agrees with \(\overline{U}_n|_{R_3} \to R_3\) over all of \(R_3\). 
\end{remark}

\subsubsection{Equation for $\Delta_{m,n}$} \label{sec:eq_for_dmn}
Code verifying all of the computations is available in the \href{https://github.com/ivogt161/construction_monodromy}{GitHub Repository}.
Recall from Remark~\ref{rem:deg6_nm} that it suffices to treat the case $2 \leq n \leq m - 2 \leq m \leq k -2$, which we will assume holds throughout this section.

\begin{lem}\label{lem:bpf}
    For any \((C, p, q) \in R_3\) and \(n \not\equiv 0, \pm 1 \pmod{k}\), the line bundle \(\omega_C(n(p-q))\) is basepoint free.
\end{lem}
\begin{proof}
    First assume that \(\omega_C(n(p-q))\) has a basepoint at one of the nodes, without loss of generality at \(r_1 = \zeta r_1\).  Let \(\nu \colon \tilde{C} \to C\) be the partial normalization at the node \(r_1 = \zeta r_1\).  Then \(\nu^*\omega_C(n(p-q))(-r_1 - \zeta r_1) \simeq \omega_{\tilde{C}}(n(p-q))\) would have a \(2\)-dimensional space of sections.  Since \(\tilde{C}\) has genus \(2\), we must have \(\omega_{\tilde{C}}(n(p-q)) \simeq \omega_{\tilde{C}}\), i.e., \(\O_{\tilde{C}}(n(p-q)) \simeq \O_{\tilde{C}}\).  This is impossible, since the only rational function on the full normalization \(\pp^1\) giving a linear equivalence between \(n \cdot 0\) and \(n \cdot \infty\) is \(t^n\) (up to scale), which does not descend to \(\tilde{C}\) since \(n \not\equiv 0 \pmod{k}\).

    If \(\omega_C(n(p-q))\) has a basepoint at a smooth point \(x \in C \smallsetminus \{q\}\), then \(\omega_C(n(p-q))(-x)\) has 2 global sections, and so is isomorphic to \(\omega_C(-y)\) for \(y \in C^{\text{sm}}\).  Pulling back to the full normalization \(\pp^1\), there would exist a rational function with a zero of order \(n\) at \(0\), a simple zero at \(y\), a simple pole at \(x\), and a pole of order \(n\) at \(\infty\), descending to \(C\).  If \(y \neq q = \infty\), then the only such function (up to scale) is \(t^n(t-y)/(t-x)\).  In order to descend to \(C\), we need that for \(i=1, 2, 3\) we have
    \[\frac{r_i^n(r_i-y)}{(r_i - x)} = \frac{\zeta^nr_i^n(\zeta r_i-y)}{(\zeta r_i - x)}.\]
    Cross-multiplying and canceling units on \(R_3\), we obtain three equations
    \begin{equation}\label{eq:decend}
        (r_i-y)(\zeta r_i-x) = \zeta^n (\zeta r_i - y)(r_i - x).
    \end{equation}
We may view these as three linear equations in $y$, whose coefficients are linear in $x$. 
If \(y = q = \infty\), then the function \(t^n/(t-x)\) on \(\pp^1\) would need to descend to \(C\), and the three relevant equations are the coefficients of \(y\) in~\eqref{eq:decend}.
In both cases, we verify in the code available at the \href{https://github.com/ivogt161/construction_monodromy}{GitHub Repository} that there are no common solutions to these equations on \(R_3\).

Finally, if \(x = q\), then the rational function \(t^n(t-y)\) on \(\pp^1\) would descend to \(C\).  This corresponds to the three equations \(r_i^n(r_i-y) = (\zeta r_i)^n(\zeta r_i - y)\) for \(i=1, 2, 3\).  This gives three linear equations in $y$; we check that the $2\times 2$ minors of the $2 \times 3$ matrix giving this linear system have no common zeros when $n \neq 0, \pm 1 \pmod k$.
\end{proof} 

Using Lemma~\ref{lem:bpf}, we have a morphism \(C \to \pp^1 \times \pp^1\) given by \(|\omega_C(n(p-q))|\times |\omega_C(m(p-q))|\).  We will first find equations describing when an effective degree \(2\) Cartier divisor \(D_1\) is collapsed under this morphism, i.e., \(D_1\) is contained in a fiber of both \(g^1_4\)'s \(|\omega_C(n(p-q))|\) and \(|\omega_C(m(p-q))|\).
This occurs exactly when there exist effective degree \(2\) Cartier divisors $D_2', D_3'$ such that $\O_{C}(D_2') \simeq \omega_C(n(p-q) - D_1)$ and $\O_C(D_3') \simeq \omega_C(m(p-q) - D_1)$. Letting \(D_2, D_3\) be the effective degree \(2\) Cartier divisors satisfying $\O_C(D_2)\simeq \omega_C(-D_2')$ and $\O_C(D_3) \simeq \omega_C(-D_3')$, we find that the condition that $D_1$ is contained in the fibers of both $g^1_4$'s is equivalent to the two rational equivalences
\begin{equation} \label{eq:2equalities}
 D_1 + nq \sim D_2 + np \qquad \text{and} \qquad D_1 + mq \sim D_3 + mp
 \end{equation}
holding on $C$.

Let $P_i(t) = t^2 - a_it + b_i$ be the defining equation of $D_i$ on the normalization \(\pp^1\). The equivalence of divisors in \eqref{eq:2equalities} holds if and only if the rational functions
$P_1(t)/(P_2(t)t^n)$
and $P_1(t)/(P_3(t)t^m)$ on the normalization descend to the nodal curve, i.e., if
\[\frac{P_1(r_i)}{P_2(r_i)r_i^n} = \frac{P_1(\zeta r_i)}{P_2(\zeta r_i) (\zeta r_i)^n} \qquad \text{and} \qquad 
\frac{P_1(r_i)}{P_3(r_i)r_i^m} = \frac{P_1(\zeta r_i)}{P_3(\zeta r_i) (\zeta r_i)^m}
\]
for $i = 1,2,3$. Clearing denominators and dividing through by $r_i^n$ (resp. $r_i^m$), which are units on \(R_3\), these become
\begin{align} 
P_1(\zeta r_i) P_2(r_i) - \zeta^n P_1(r_i) P_2(\zeta r_i) &= 0  \label{a2b2} \\
P_1(\zeta r_i) P_3(r_i) - \zeta^m P_1(r_i) P_3(\zeta r_i) &= 0 \label{a3b3}
\end{align}
for $i = 1,2,3$.
This gives a system of $6$ equations in the $6$ variables $a_1,b_1,a_2,b_2,a_3,b_3$ whose coefficients are polynomials in the $r_i$. We first eliminate the variables $a_2,b_2$. To do so, we expand $P_2(r_i) = r_i^2 - a_2r_i + b_2$ and $P_2(\zeta r_i) = (\zeta r_i)^2 - a_2 \zeta r_i + b_2$ in \eqref{a2b2} to obtain three equations
\begin{equation} \label{eq:3eq_for_n} \underbrace{(P_1(r_i) \zeta^{n+1} r_i - P_1(\zeta r_i) r_i)}_{A_i} a_2 + \underbrace{(P_1(\zeta r_i) - \zeta^n P_1(r_i))}_{B_i} b_2 + \underbrace{r_i^2P_1(\zeta r_i) - \zeta^{n+2} r_i^2 P_1(r_i)}_{C_i} = 0,
\end{equation}
for $i = 1,2,3$.
We may view $A_i, B_i, C_i$ as polynomials in $a_1$ and $b_1$ whose coefficients are polynomials in the $r_i$. 
The three affine linear equations \eqref{eq:3eq_for_n} for $i = 1,2,3$ have a common solution for $a_2, b_2$ when the matrix
\[N = \left(\begin{matrix} A_1 & B_1 & C_1 \\ A_2 & B_2 & C_2 \\
A_3 & B_3 & C_3 \end{matrix}\right)\]
has vanishing determinant.

Expanding \eqref{a3b3} in a similar fashion, we obtain three affine linear equations in $a_3$ and $b_3$. In fact, the coefficients of these equations are the same as in \eqref{eq:3eq_for_n} where $\zeta^n$ is replaced with $\zeta^m$. Call these coefficients $AA_i, BB_i, CC_i$ so that there exists a common solution $a_3,b_3$ to \eqref{a3b3} for $i = 1, 2, 3$ when the matrix
\[M = \left(\begin{matrix} AA_1 & BB_1 & CC_1 \\ AA_2 & BB_2 & CC_2 \\
AA_3 & BB_3 & CC_3 \end{matrix}\right)\]
has vanishing determinant. 
We may view $\det N$ and $\det M$ as polynomials in $a_1$ and $b_1$ whose coefficients are polynomials in the $r_i$. 

Our original six equations \eqref{a2b2} and \eqref{a3b3} have a common solution when $\det N$ and $\det M$ have a common solution.

\begin{lem}\label{lem:nodes}
For any $(C, p, q) \in R_3$, the only value of $(a_1, b_1)$ such that $\det N (a_1, b_1) = \det M(a_1, b_1) = 0$ and  $P_1(r_i) = 0$ or $P_1(\zeta r_i) = 0$ is $(a_1, b_1) = (r_i + \zeta r_i, \zeta r_i^2)$. 

In particular, the degree $2$ divisors given by the vanishing of $P_1(t)$ on the normalization for $P_1(t)$ satisfying
\eqref{a2b2} and \eqref{a3b3}
are either precisely the preimage of a node or have support disjoint from the preimage of any node.
\end{lem}
\begin{proof}
First suppose that $P_1$ satisfies \eqref{a2b2} and \eqref{a3b3} and $P_1(r_i) = 0$. The condition $P_1(r_i) = 0$ is the same as $b_1 = a_1 r_i - r_i^2$. We therefore substitute $b_1 = a_1 r_i - r_i^2$ into $\det N$ and $\det M$. This gives rise to two degree $3$ polynomials in $a_1$ whose coefficients are polynomials in the $r_i$. 
They both are divisible by $(a_1 - (r_i + \zeta r_i))$. This accounts for the solution $(a_1, b_1) = (r_i + \zeta r_i, \zeta r_i^2)$ mentioned above. To show that there are not any other solutions, we divide them both by $(a_1 - (r_i + \zeta r_i))$ and show that the resultant of the remaining degree $2$ polynomials in $a_1$ is a unit on $R_3$.

Similarly $P_1(\zeta r_i) = 0$ is equivalent to $b_1 = a_1 \zeta r_i - (\zeta r_i)^2$. We also make this substitution into $\det M$ and $\det N$. Again, they have the common factor $(a_1 - (r_i + \zeta r_i))$, but after dividing out this common factor, the resultant of the remaining two degree $2$ polynomials is a unit on $R_3$.
\end{proof}

Now we would like to parameterize the common solutions to $\det M$ and $\det N$.
We can accomplish this by eliminating $b_1$. To do so, we write
\[\det N = N_0 + N_1b_1 + N_2b_1^2 + N_3b_1^3 \qquad \text{and} \qquad
\det M = M_0 + M_1 b_1 + M_2 b_1^2 + M_3b_1^3
\]
where $N_i$ and $M_i$ are polynomials in $a_1$ whose coefficients are polynomials in the $r_j$ for \(j=1,2,3\). 
In particular, we find
\begin{align}
N_3 &= (r_1 - r_3)(r_2-r_1)(r_3-r_2)(\zeta^n - 1)(\zeta^{n+1} - 1)(\zeta^{n+2} - 1) \notag \\ 
M_3 &= 
(r_1 - r_3)(r_2-r_1)(r_3-r_2)(\zeta^m - 1)(\zeta^{m+1} - 1)(\zeta^{m+2} - 1).\label{eq:M3}
\end{align}
Since $2 \leq n \leq m-2  < m \leq k -2$, we see that $N_3$ is a unit on $R_3$.

The two polynomials $\det N$ and $\det M$ in $b_1$ have a common solution when their resultant vanishes. 
Since \(N_3\) is a unit, up to units,  their resultant is computed by the determinant of the $6 \times 6$ matrix
\begin{equation}\label{eq:6x6}
\left(\begin{matrix} 
N_0 & N_1 & N_2 & N_3 & 0 & 0 \\
0 & N_0 & N_1 & N_2 & N_3 & 0  \\
0 & 0 & N_0 & N_1 & N_2 & N_3 \\
M_0 & M_1 & M_2 & M_3 & 0 & 0 \\
0 & M_0 & M_1 & M_2 & M_3 & 0  \\
0 & 0 & M_0 & M_1 & M_2 & M_3
\end{matrix} \right).\end{equation}
This yields a degree $9$ polynomial in $a_1$ whose coefficients are polynomials in the $r_i$. 
Because this polynomial is not identically zero, it has finitely many solutions, showing that the morphism \(C \to \pp^1 \times \pp^1\) given by \(|\omega_C(n(p-q))|\times |\omega_C(m(p-q))|\) is birational onto its image.  Since the image is a $(4,4)$ curve on $\pp^1 \times \pp^1$, it necessarily has arithmetic genus \(9\).
In other words, the sum of the \(\delta\)-invariants of the singularities of the image is \(9\).

Of course, $C$ itself already has three nodes obtained by identifying $r_i$ and $\zeta r_i$ for $i = 1, 2, 3$. These nodes correspond to
$a_1 = r_i + \zeta r_i$ and $b_1 = r_i^2\zeta$ and indeed, this degree $9$ polynomial is divisible by $\prod_{i=1}^3 (a_1  - (r_i + \zeta r_i))$. The degree $9$ polynomial is also divisible by 
\[(\zeta^n - 1)^3 (\zeta^m - 1)^3 (\zeta - 1)^3 (\zeta^n - \zeta^m)^3 \zeta^6 \cdot r_1r_2r_3 \prod_{i \neq j} (r_i \zeta - r_j)(r_i - r_j)^3,\]
which is invertible on $\R_3$ since $n, m \neq 0$ and $n \neq m$ and the points $r_i$ do not collide with each other, the $\zeta r_j$, or $0$ or $\infty$ on $\R_3$.
Dividing out these three trivial zeros and extraneous factors,
we are left with a degree $6$ polynomial
\begin{equation} \label{eq:deg6} 
u_{m,n}(a_1) \colonequals c_0 + c_1a_1 + c_2a_1^2 + c_3a_1^3 + c_4 a_1^4 + c_5a_1^5 + c_6a_1^6
\end{equation}
where each $c_i$ is a polynomial in the $r_j$.
We define $\mathcal{U}_{m,n} \to R_3$ to be the degree $6$ cover given by \eqref{eq:deg6}.

We next verify that \(u_{m,n}(r_i + \zeta r_i)\) is not identically zero for \(i=1, 2, 3\).
We compute
\begin{equation}
s_{m,n} \colonequals u_{m,n}(r_1 + \zeta r_1)u_{m,n}(r_2 + \zeta r_2)u_{m,n}(r_3 + \zeta r_3)
\end{equation}
as a polynomial in the elementary symmetric functions \(e_1, e_2, e_3\).  Then we specialize at \((e_1, e_2, e_3) = (0, 0, 1)\) and find:
\begin{equation} s_{m,n}(0,0,1) = -(\zeta^2 + \zeta + 1)^3 H_1(m,n)^3 H_2(m,n)^6,
\end{equation}
where
\begin{align*}
    H_1(m,n) &\colonequals \zeta^{2+m+n} + \zeta^{1+m+n} + \zeta^2 - 3\zeta^{1+m} - 3\zeta^{1+n} + \zeta^{m+n} + \zeta + 1 \\
    H_2(m,n) &\colonequals  \zeta^{4+m+n} + 2\zeta^{3+m+n} - 3\zeta^{2+m} - 3\zeta^{2+n} + 2\zeta + 1.
\end{align*}

\begin{lem}\label{lem:H1H2}
    Suppose that \(2 \leq m,n \leq k-2\).  Then \(H_1(m,n)\neq 0\) and \(H_2(m, n) \neq 0\).
\end{lem}
Notice that the \(H_i(m,n)\) are sums of twelve roots of unity.  Using \cite{poonen}, we study when such sums can be zero in Section~\ref{sec:roots}, and prove the lemma there.

\begin{remark}\label{rem:umn}
The above computation that \(u_{m,n}(r_i + \zeta r_i)\) is not identically zero establishes that 
\(\det N(a_1, b_1) =0\) and \(\det M(a_1, b_1) = 0\) are transverse at \((a_1, b_1) = (r_i + \zeta r_i, \zeta r_i^2)\) for general \((r_1, r_2, r_3) \in R_3\).  Together with Lemma~\ref{lem:nodes}, this shows that
for general \((C, p, q) \in R_3\), the divisors \(D_1\) satisfying~\eqref{eq:2equalities} are not supported at the nodes of \(C\).  From this, we conclude that 
for general \((C, p, q) \in R_3\),
the solutions of \eqref{eq:deg6}
agree with the fiber of $\overline{U}_{m,n}|_{R_3} \to R_3$.
\end{remark}

Since we have established that \(\mathcal{U}_{m,n}\to R_3\) is generically isomorphic to \(\overline{U}_{m,n}|_{R_3} \to R_3\), it remains to compute the discriminant \(\delta_{m,n}\) of \(u_{m,n}(a_1)\) in \eqref{eq:deg6}.
The $c_i$ are symmetric polynomials in the $r_j$, so we can view them as polynomials in the elementary symmetric polynomials $e_1, e_2, e_3$.
Substituting $(e_1, e_2,e_3) = (0,1,0)$ into the discriminant, we obtain
\begin{align}  \notag
\delta_{m,n}(0, 1, 0) &= 
-64 \cdot (\zeta^{n-1}- 1)(\zeta^{m-1} - 1)(\zeta^n - \zeta^m)^4(\zeta^n - 1)^4 (\zeta^m - 1)^4(\zeta + 1)^4(\zeta - 1)^6\zeta^{17}  \\
& \qquad \cdot (\zeta^n - \zeta^{m+1})(\zeta^{n+1} -\zeta^m)(\zeta^{n+1} - 1)^7(\zeta^{m+1} - 1)^7 h(m,n)^4 h(n,m)^4 \label{eq:dmns}
\end{align}
where
\[h(m,n) = -\zeta^{4+m+n} + \zeta^{3+m+2n} + \zeta^{3+2n} - \zeta^{2+m+n} - 2\zeta^{2+2n} + 2\zeta^{2+m} + \zeta^{2+n} - \zeta^{1+m} - \zeta + \zeta^n.\]
Since $m, n \neq 0, \pm 1$ and $m - n \neq 0, \pm 1$ and $k > 2$, all of the factors in \eqref{eq:dmns} are non-zero except possibly $h(m, n)$ and $h(n, m)$.
The following lemma classifies when these sums of roots of unity vanish. We defer the proof to Section \ref{sec:roots}.

\begin{lemma} \label{lem:4exceptions}
Suppose $2 \leq m, n \leq k -2$ and $|m - n| > 1$.
If $h(m,n) = 0$, then one of the following holds
\begin{enumerate}
\item $k = 10$ and $n = 2$ and $m = 7$
\item $k =  18$ and $n = 2$ and $m = 14$
\item $k =  30$ and $n = 3$ and $m = 27$
\item $n +1 = k/2$ and $m = 2n$
\end{enumerate}
\end{lemma}

\begin{corollary}
If $(k, n, m)$ satisfy $2 \leq n \leq m - 2$ and $m \leq k -2$ and 
$\delta_{m,n}(0, 1, 0) = 0$, then $(k,n, m)$ satisfy one of (1) -- (4) in Lemma \ref{lem:4exceptions}.
\end{corollary}
\begin{proof}
If $\delta_{m,n}(0,1,0) = 0$, then $h(m,n)h(n,m) = 0$. The $m, n$ for which $h(n,m) = 0$ are obtained by reversing $m$ and $n$ in Lemma \ref{lem:4exceptions}, but none of these satisfy the constraint  $2 \leq n \leq m - 2$ and $m \leq k -2$.
\end{proof}

\textbf{The case $m \neq 2n$ or $n + 1 \neq k/2$.} Outside of (1)--(4) in Lemma \ref{lem:4exceptions}, we have $\delta_{m,n}(0, 1,0) \neq 0$, so we may conclude that $\Delta_{p+q}^1$ is not contained in $\Delta_{m,n}$.
We will deal with each of the exceptional cases in Lemma \ref{lem:4exceptions} by substituting
\begin{equation} \label{eq:other_sub} (e_1, e_2, e_3) = (\zeta^2 + 3\zeta + 1 + 2(\zeta+1)\xi, \zeta, \zeta^2) = (\xi^4 + 2\xi^3 + 3\xi^2 + 2\xi + 1, \xi^2, \xi^4)
\end{equation}
into $\delta_{m,n}$ and observing that the result is nonzero, and hence by \eqref{eq:ourpts}, $\Delta^1_{p+q}$ is not contained in $\Delta_{m,n}$.
In the first three cases, we compute the quantity
\begin{equation} \delta_{m,n}(\xi^4 + 2\xi^3 + 3\xi^2 + 2\xi + 1, \xi^2, \xi^4) \neq 0
\end{equation}
directly in the $2k$th cyclotomic field for $(k, n, m) = (10, 2, 7), (18, 2, 14), (30, 3, 27)$. It remains to treat the infinite family in the fourth case.

\medskip
\textbf{The special case $n + 1 = k/2$ and $m = 2n$.}
In this case, we have $\zeta \zeta^n = -1$ and $\zeta^m = (\zeta^n)^2$, which simplifies the calculations.  In particular, \(\zeta^n = - \zeta^{-1}\) and \(\zeta^m = \zeta^{-2}\), so our expressions are Laurent polynomials in \(\zeta\) (with no dependence on \(m\) and \(n\)).
In this case, it turns out that $M_3 = 0$ by \eqref{eq:M3}. Thus, when searching for common solutions of $\det N$ and $\det M$, we instead compute the resultant as the determinant of the $5 \times 5$ matrix
\[\left(\begin{matrix} 
 N_0 & N_1 & N_2 & N_3 & 0  \\
 0 & N_0 & N_1 & N_2 & N_3 \\
M_0 & M_1 & M_2 & 0 & 0 \\
0 & M_0 & M_1 & M_2 & 0  \\
0 & 0 & M_0 & M_1 & M_2
\end{matrix} \right).\]
This determinant differs from the determinant of the \(6 \times 6\) matrix in \eqref{eq:6x6} by \(N_3\), which is a unit.
This yields a degree $9$ polynomial in $a_1$ which is again divisible by $\prod_{i=1}^3 (a_1 - (r_i + \zeta r_i))$. Dividing out this degree $3$ polynomial and other factors which are invertible on $\R_3$, we are left with a degree $6$ polynomial 
\begin{equation} \label{eq:deg6b} 
c_0 + c_1a_1 + c_2a_1^2 + c_3a_1^3 + c_4 a_1^4 + c_5a_1^5 + c_6a_1^6
\end{equation}
whose discriminant is the defining equation $\delta_{m,n}$ of $\Delta_{m,n}$. This time, we substitute \eqref{eq:other_sub} 
into \(\delta_{m,n}\) and find
\begin{equation} \label{eq:otherd} \delta_{m,n}(\xi^4 + 2\xi^3 + 3\xi^2 + 2\xi + 1, \xi^2, \xi^4) = -64 \cdot \xi^{24}(\xi^2 - \xi + 1)(\xi^2 + 1)(\xi^4 + 1)^2p_{11}(\xi)^4p_{12}(\xi) p_{28}(\xi)^2 
\end{equation}
where each $p_d(\xi)$ is a polynomial of degree $d$ in $\xi$ with nonnegative integer coefficients recorded in the code. If we take $\xi$ to be the $2k$th root of unity with minimal positive argument (since \(k\) is even, both square roots of a primitive \(k\)th root of unity are primitive \(2k\)th roots of unity, and so the possible choices of \(\xi\) are all Galois conjugate),
then once $k > 28$, all powers $\xi^i$ with $1 \leq i \leq 28$ have positive imaginary part. In particular, $p_d(\xi) \neq 0$ for $d = 11, 12, 28$. 
For $6 \leq k \leq 28$, we 
evaluate \eqref{eq:otherd} directly in the $2k$th cyclotomic field and find it is always non-zero.
This concludes the proof that $\Delta^1_{p+q}$ is not contained in $\Delta_{m,n}$, which in turn concludes the proof of Lemma \ref{lem:non_containments}.

\subsubsection{Sums of roots of unity}
\label{sec:roots}

In this section we prove Lemmas~\ref{lem:H1H2} and \ref{lem:4exceptions}.  
Code verifying all computational claims can be found in our \href{https://github.com/ivogt161/construction_monodromy}{GitHub Repository}.

Since the negative of a root of unity is also a root of unity,
each of the quantities \(H_1(m,n)\), \(H_2(m,n)\), and \(h(m,n)\) is a sum of twelve roots of unity (where repeats are allowed to account for the fact that some terms have coefficient $2$ or \(3\)).
We can keep track of the $12$ terms in each of these sums by referring to the length $12$ list {\bf expn} of exponents of \(\zeta\) (appearing with multiplicity):

\begin{align*}
    \textbf{expn}_{H_1} &= [2+m+n, 1+m+n, 1+m, 1+m, 1+m, 1+n, 1+n, 1+n, m+n, 2, 1, 0] \\
    \textbf{expn}_{H_2} &= [4+m+n, 3+m+n, 3+m+n, 2+m, 2+m, 2+m, 2+n, 2+n, 2+n, 1, 1, 0] \\
    \textbf{expn}_{h} &=  [4+m+n, 3+m+2n, 3+2n, 2+m+n, 2+2n, 2 + 2n, 2+m, 2+m, 2+n, \\
    & \qquad \qquad \qquad \qquad \qquad \qquad \qquad \qquad \qquad \qquad \qquad \qquad \qquad \qquad \qquad 1+m, 1, n].
\end{align*}

The problem of when a sum of $12$ roots of unity is zero was studied in detail in \cite[Section 3]{poonen}. We call such a sum a \defi{relation} involving twelve roots of unity.  Any such sum is obtained as a sum of \defi{minimal relations}, defined as those for which no proper subsum vanishes, where a \defi{subsum} means a sum of a subset of the twelve terms.  Hence, we may associate to a relation with twelve terms a partition of twelve corresponding to the subsums that are minimal relations. Examples of minimal relations include \(R_p\), which means \(\zeta_p^{p-1} + \cdots + \zeta_p+1\), where \(\zeta_p\) is a primitive \(p\)th root of unity.  
Of course, one could \defi{rotate} this relation --- i.e., multiply this expression by any root of unity --- to obtain another minimal relation, which we call a relation of \defi{type} \(R_p\).
Not every minimal relation is of type \(R_p\); for example, if \(\zeta_5\) is a primitive \(5\)th root of unity and \(\zeta_3\) is a primitive \(3\)rd root of unity, then 
\[(\zeta_5^4 +\zeta_5^3 + \zeta_5^2 + \zeta_5 + 1) - (\zeta_3^2 + \zeta_3 + 1) = \zeta_5^4 +\zeta_5^3 + \zeta_5^2 + \zeta_5  -\zeta_3^2 - \zeta_3\]
is a minimal relation with 6 terms.  Following the notation in \cite{poonen}, we say that this is a minimal relation of type \((R_5: R_3)\).  In general, a minimal relation of type $(R_p: R_{q_1},\ldots, R_{q_s})$ involves subtracting rotations of each of the \(R_{q_i}\) from \(R_{p}\) so that each rotated \(R_{q_i}\) cancels exactly one term from \(R_p\).  Even up to rotation, there can be more than one relation of a given type.
The different possible decompositions of a sum of $12$ roots of unity into a sum of minimal relations are listed in \cite[Table 2]{poonen}, which we copy and add to in Table~\ref{tab:types}.

The key fact is that, after possibly rotating, these minimal relations involve roots of unity of \emph{bounded order}. Precisely, after rotation, a relation of type $(R_p: R_{q_1},\ldots, R_{q_s})$ involves roots of unity of order dividing $\mathrm{lcm}(2,p,q_1, \ldots, q_s)$. Here, $2$ is included in this lcm to account for the fact that these minimal relations involve signs. It follows that the \emph{ratios} of terms appearing in a minimal relation of type $(R_p: R_{q_1},\ldots, R_{q_s})$ always have order dividing $\mathrm{lcm}(2,p,q_1, \ldots, q_s)$.
Concretely, suppose that we have decomposed one of $H_1(m,n), H_2(m,n),$ or $h(m,n)$ into minimal relations. This gives a decomposition of $\mathbf{expn}$ into subsets corresponding to exponents appearing in the same minimal relation.
If $\delta$ appears as a difference of exponents in one of these subsets corresponding to a minimal relation of type $(R_p: R_{q_1}, \ldots, R_{q_s})$, then $2\delta \mathrm{lcm}(2,p,q_1, \ldots, q_s)$ is a multiple of $k$. Here, we include an extra $2$ to account for the fact that we have signs in our original sum.  For a given row of \cite[Table 2]{poonen}, let $L$ be the lcm of the quantities $\mathrm{lcm}(2,p,q_1, \ldots, q_s)$ over all relation types 
$(R_p:R_{q_1},\ldots,R_{q_s})$ appearing in that row of the table. That is, $L$ is the lcm of $2$ and all primes appearing as subscripts in a given row.  We record this data in Table~\ref{tab:types}.

\begin{table}
\centering
\begin{tabular}{c|c|c|c|c|c}
Partition \(\mathsf{p}\) & $D_{H_1}$ & $D_{H_2}$ & $D_{h}$ & Relation type & $L$ \\
\hline\hline
12 & 0 & 0 & 1 & $(R_7 : 5R_3)$ & 42 \\ \cline{5-6}
   && & & $(R_7 : R_5, 2R_3)$ & 210 \\ \cline{5-6}
   &&&& $(R_7 : (R_5 : R_3), R_3)$  & 210\\ \cline{5-6}
   &&&& $(R_7 : (R_5 : 2R_3))$ & 210 \\ \cline{5-6}
   &&&& $(R_{11} : R_3)$ & 66 \\ \hline
10,2 &0 & 0&2 & $(R_7 : 3R_3) + R_2$ & 42 \\ \cline{5-6}
     &&&& $(R_7 : R_5) + R_2$ & 70 \\ \hline
9,3 & 0& 0& 3 & $(R_5 : 4R_3) + R_3$ & 30 \\ \cline{5-6}
    &&&& $(R_7 : 2R_3) + R_3$ & 42 \\ \hline
8,2,2 & 1& 0& 4 & $(R_5 : 3R_3) + 2R_2$ & 30 \\ \cline{5-6}
      &&&& $(R_7 : R_3) + 2R_2$ & 42 \\ \hline
7,5 & 0& 0& 3 & $(R_5 : 2R_3) + R_5$ & 30 \\ \cline{5-6}
    &&&& $R_7 + R_5$ & 70 \\ \hline
7,3,2 & 2& 0& 6 & $(R_5 : 2R_3) + R_3 + R_2$ & 30 \\ \cline{5-6}
      &&&& $R_7 + R_3 + R_2$ & 42 \\ \hline
6,6 & 0& 0& 3 & $2(R_5 : R_3)$ & 30 \\ \hline
6,3,3 & 2& 1& 5 & $(R_5 : R_3) + 2R_3$ & 30 \\ \hline
6,2,2,2 & 2& 1& 8 & $(R_5 : R_3) + 3R_2$ & 30 \\ \hline
5,5,2 & 2& 1& 6 & $2R_5 + R_2$ & 10\\ \hline
5,3,2,2 & 3& 1& 9 & $R_5 + R_3 + 2R_2$ & 30 \\ \hline
3,3,3,3 & 3& 1& 8 & $4R_3$ & 6 \\ \hline
3,3,2,2,2 & 3& 2& 12&  $2R_3 + 3R_2$ & 6\\ \hline
2,2,2,2,2,2 & 4& 2& 12 & $6R_2$ & 2 \\ \hline
\end{tabular}
\vspace{5pt}
\caption{Minimal relation types for sums of twelve roots of unity. The first and fifth columns are copied from \cite[Table 2]{poonen}.}\label{tab:types}
\end{table}

\begin{proof}[Proof of Lemma~\ref{lem:H1H2}]
Assuming that \(H_1(m,n) = 0\) (respectively, \(H_2(m,n) = 0\)), we consider each possible partition \(\mathsf{p}\) of \(12\) corresponding to the sizes of minimal relations.  That is, we consider each possible row of
Table~\ref{tab:types}.

For each (list) partition \(\mathsf{r}\) of \(\textbf{expn}_{H_1}\) (respectively, \(\textbf{expn}_{H_2}\)) into subsets of sizes prescribed by \(\mathsf{p}\), our code defines the list 
\(\textbf{Ratios} \colonequals \textbf{Ratios}_{\mathsf{r}}\)
to be the list of all pairwise differences between exponents appearing in the same subset in \(\mathsf{r}\).
If \(0\) appears in \(\textbf{Ratios}\), 
then it must correspond to a pair occurring with the same sign (since equal exponents only occur for terms having the same sign in \(H_1(m,n)\), \(H_2(m,n)\))
and hence this is never a minimal relation by \cite[Theorem 3 and Table 1]{poonen}.
Otherwise, $2\delta L$ is a multiple of $k$ for all $\delta$ in \(\textbf{Ratios}\). 
Hence, if $d$ is any integer linear combination of elements of \(\textbf{Ratios}\), we also have that $2dL$ is a multiple of $k$.

In every partition \(\mathsf{r}\) of \(\textbf{expn}_{H_1}\) (respectively, \(\textbf{expn}_{H_2}\)) where \(0\) is not in \(\textbf{Ratios}\), we search for an integer linear combination of elements of \(\textbf{Ratios}\) that is a constant $d$ (not involving $m$ and $n$). To accomplish this we write $\delta = am + bn + c$ for each $\delta$ in  \(\textbf{Ratios}\) and solve for a rational linear combination of the resulting vectors $\{(a, b, c)\}$ which is equal to $(0, 0, 1)$. If this is possible, the common denominator of the coefficients of the linear combination yields $d\in \zz$ such that $(0, 0, d)$ is an \textit{integer} linear combination of the $\{(a, b, c)\}$. 
We define \(D_{H_1} = D_{H_1}(\mathsf{p})\) (respectively, \(D_{H_2}= D_{H_2}(\mathsf{p})\)) to be the maximum over all \(d\) appearing for a list partition \(\mathsf{r}\) with sizes given by \(\mathsf{p}\).  
If \(0 \in \mathbf{Ratios}_{\mathsf{r}}\) for all list partitions \(\mathsf{r}\) of \(\textbf{expn}_{H_1}\) (respectively, \(\textbf{expn}_{H_2}\)) with sizes specified by \(\mathsf{p}\), then we set \(D_{H_1}(\mathsf{p}) = 0\) (respectively, \(D_{H_2}(\mathsf{p}) = 0\)) by convention.  These values are recorded in Table~\ref{tab:types}.

If no such \(d\) is found for a given partition \(\mathsf{r}\) of \(\textbf{expn}_{H_1}\) (respectively, \(\textbf{expn}_{H_2}\)), 
we use our assumptions \(m,n \not\equiv 0, \pm 1 \pmod{k}\) to rule these exceptional cases out as follows.  The key idea is that the only minimal relation of size \(2\) is of type \(R_2 = 1 + -1\).  Hence, in each grouping of two, if the two terms appear with opposite sign, then the two exponents must be equal modulo $k$. If the two terms appear with the same sign, then the difference of the two exponents must be an odd multiple of $k/2$.  

We begin with the case \(H_1(m,n)=0\). Notice that the monomials \(1 = \zeta^0\) and \(\zeta^{m+n}\) appear with the same sign in \(H_1(m,n)\), and that \(-3\zeta^{1+m}\) and \(-3\zeta^{1+n}\) appear with the same sign in \(H_1(m,n)\).  So if the pairs \((0, m+n)\) and \((1+m, 1+n)\) both appear in a partition \(\mathsf{r}\) of \(\textbf{expn}_{H_1}\), then \(m + n \equiv k/2 \pmod{k}\) and \(m - n \equiv k/2 \pmod{k}\), so \(m, n \equiv 0 \pmod{k/2}\) and one of them is \(0 \pmod{k}\), which is impossible.  For all exceptional \(\mathsf{r}\) where no \(d\) was found, this suffices to rule out the partition.

In the case \(H_2(m,n) = 0\), the monomials \(2\zeta\) and \(-3\zeta^{2+n}\) (respectively, \(2\zeta\) and \(-3\zeta^{2+m}\)) appear with opposite signs.  Therefore, if either of the pairs \((1, 2+n)\) or \((1, 2+m)\) appear in a partition of \(\textbf{expn}_{H_2}\), then \(n+1 \equiv 0 \pmod{k}\) or \(m+1 \equiv 0 \pmod{k}\), which is impossible.  For all exceptional \(\mathsf{r}\) where no \(d\) was found, this suffices to rule out the partition.

It follows that the only way that \(H_1(m,n) = 0\) (respectively \(H_2(m,n) = 0\)) is if for some partition \(\mathsf{p}\) of \(12\), $k$ divides $2dL(\mathsf{p})$ for some $d \leq D_{H_1}(\mathsf{p})$ (respectively, \(d \leq D_{H_2}(\mathsf{p})\)).
For each $k$ appearing as a divisor of $2dL$ for some $d \leq D$ and $L$ in a row of Table \ref{tab:types}, we compute $H_1(m, n)$ and \(H_2(m,n)\) directly in the $k$th cyclotomic field and verify that it is never \(0\).
\end{proof}

\begin{proof}[Proof of Lemma~\ref{lem:4exceptions}]
We follow the same strategy as in the Proof of Lemma~\ref{lem:H1H2} for \(h(m,n) = 0\). 
We consider each possible partition \(\mathsf{p}\) of \(12\) in turn.
For each list partition \(\mathsf{r}\) of \(\textbf{expn}_h\) into subsets of sizes prescribed by \(\mathsf{p}\), 
we try to find an integer $d$ which is an integer linear combination of the differences of exponents appearing in the same subset.  For any such \(d\), we know that $2dL$ is a multiple of $k$ if \(\mathsf{r}\) corresponds to a decomposition of \(h(m,n)=0\) into minimal relations.  We define \(D_h = D_h(\mathsf{p})\) to be the maximum over all such \(d\) appearing for \(\mathsf{p}\) and record these values in Table~\ref{tab:types}.

If we have an exceptional partition \(\mathsf{r}\) of \(\textbf{expn}_h\) for which no such \(d\) is found, we again consider the pairs of exponents appearing together in subsets of size \(2\). In \(h(m,n)\), the monomials \(-\zeta\) and \(\zeta^{2+n}\) (respectively, \(-\zeta\) and \(\zeta^{2+m}\)) appear with opposite signs.  Thus, if $(1,n+2)$ or \((1, m+2)\) are grouped together, then $n+1 \equiv 0 \pmod{k}$ or \(m+1 \equiv 0 \pmod{k}\), which is a contradiction.  
Similarly,
if $(n,m+1)$ are grouped together, then $n \equiv m+1 \pmod{k}$, which is a contradiction, and
if $(n+2,m+1)$ are grouped together, then $n \equiv m - 1 \pmod{k}$, which is a contradiction.

Removing exceptional partitions \(\mathsf{r}\) that can be ruled out by one of these arguments, we find that in every remaining exceptional partition of \(\textbf{expn}_h\),  
$(2n + 2, m + 2)$ are always grouped together (which implies that \(m \equiv 2n \pmod{k}\)), and additionally either 
$(n+2,2n+3)$ or $(1, 2n + 3)$ are grouped together.  In the first case, 
since \(\zeta^{2+n}\) and \(\zeta^{3+2n}\) appear with the same sign, we have $n+1 \equiv k/2 \pmod{k}$.  
Hence \(n = k/2 - 1\) (since \(1 < n < k\)) and \(m = 2n\), which is the exceptional family (4).
In the second case,
since \(-\zeta\) and \(\zeta^{3+2n}\) appear with opposite signs, we have $2n+2 \equiv 0 \pmod{k}$.  
If \(k\) were odd, then we would have \(n \equiv -1 \pmod{k}\), which is impossible.  Hence \(n+1 \equiv 0 \pmod{k/2}\) and again we have \(n = k/2 - 1\) and \(m = 2n\).
Therefore, this again lives in the exceptional family (4).

Outside of case (4),
it follows that if \(h(m,n)=0\), then $k$ divides $2dL$ for some $d \leq D_h$.
For each $k$ appearing as a divisor of $2dL$ for some $d \leq D_h$ and $L$ in a row of Table \ref{tab:types}, we compute $h(m, n)$ directly in the $k$th cyclotomic field. If condition (4) is not satisfied, the only cases where $h(m,n) = 0$ are (1), (2), (3).
\end{proof}

\bibliographystyle{amsalpha} 
\bibliography{monodromy.bib}

\end{document}